\documentclass[11pt,a4paper]{amsart}
\usepackage[left=3cm, right=2.5cm]{geometry}
\usepackage[T1]{fontenc}
\usepackage{amssymb, amsmath, amsfonts}
\usepackage{enumitem}
\usepackage{amsthm}
\usepackage{tikz-cd}
\usepackage{orcidlink}
\usepackage{doi}

\usepackage{url}
\usepackage[utf8]{inputenc}
\usepackage[british]{babel}
\usepackage{xcolor}
\usepackage{todonotes}
\usepackage{nameref,cleveref, hyperref}
\usepackage{csquotes}
\usepackage{nccmath}
		{\end{pmatrix}\end{smallsize}}%

\newtheorem{thm}{Theorem}[section]
\newtheorem{theorem}[thm]{Theorem}
\newtheorem{lemma}[thm]{Lemma}
\newtheorem{corollary}[thm]{Corollary}
\newtheorem{proposition}[thm]{Proposition}

\newtheorem*{thm*}{Theorem}
\theoremstyle{definition}
\newtheorem{definition}[thm]{Definition}
\newtheorem{remark}{Remark}[section]
\newtheorem{example}{Example}[section]
\crefname{conjecture}{Conjecture}{Conjectures}

\newcommand{\F}{\mathbb{F}}

\newcommand{\Z}{\mathbb{Z}}
\newcommand{\Q}{\mathbb{Q}}
\newcommand{\R}{\mathbb{R}}

\DeclareMathOperator{\M}{M}
\DeclareMathOperator{\Or}{O}
\DeclareMathOperator{\SO}{SO}
\DeclareMathOperator{\GL}{GL}
\DeclareMathOperator{\SL}{SL}
\newcommand{\so}{\mathfrak{so}}

\DeclareMathOperator{\nrd}{nrd}
\DeclareMathOperator{\Ram}{Ram}
\DeclareMathOperator{\diag}{diag}
\DeclareMathOperator{\cl}{cl}
\DeclareMathOperator{\cay}{cay}
\DeclareMathOperator{\Cl}{Cl}
\newcommand{\quat}[3]{\left(\frac{#1,#2}{#3}\right)}  
\newcommand{\Zloc}{\Z_{(p)}}	
\newcommand{\sk}{\mathfrak{s}}	
\newcommand{\Kt}{\widetilde{K}}
\newcommand{\Pt}{\widetilde{P}}
\newcommand{\one}{\mathbf{1}}

\newcommand{\be}{\boldsymbol{e}}
\newcommand{\bv}{\boldsymbol{v}}
\newcommand{\bw}{\boldsymbol{w}}
\newcommand{\bx}{\boldsymbol{x}}
\newcommand{\bd}{\boldsymbol{d}}
\newcommand{\bi}{\mathbf{i}}
\newcommand{\bj}{\mathbf{j}}
\newcommand{\bk}{\mathbf{k}}

\date{}

\usepackage[
    backend=biber,
    style=ieee,
    sorting=nyt
]{biblatex}
\begin{document}

\title[On the $p$-adic cofiltration of special orthogonal groups]{On the $p$-adic cofiltration of special orthogonal groups}

\author[A.~Dioguardi Burgio]{Alessandro Dioguardi Burgio~\orcidlink{0000-0003-0856-0144}}

\email{alessandro.dioguardiburgio@unipa.it}

\address[Alessandro Dioguardi Burgio]{Dipartimento di Ingegneria, Università degli Studi di Palermo, Viale delle Scienze, 90128 Palermo, Italy.}

\begin{abstract}
    Given a non-degenerate ternary quadratic form $q$ over $\Q$, we show that the denominators of the matrices of the special orthogonal group $\SO(q,\Q)$ are bounded at a prime $p$ if and only if the corresponding quaternion algebra ramifies at $p$. We give explicit conditions on a diagonal form under which no denominator is divisible by $p$, so that $\SO(q,\Q)$ can be reduced modulo every power of $p$. The images of these reductions form an inverse system whose limit is the compact group $\SO(q,\Q_p)$, in which $\SO(q,\Q)$ is dense; these results extend to an arbitrary number field. For odd $p$ and every such diagonal form, we determine the orders of all the finite quotients. For the standard form and $p=2$, we study in depth the finite groups obtained by the reductions: we compute their orders, we determine the lower central series, the exponent and the nilpotency class of their Sylow $2$-subgroups. This proves open conjectures on the 2-adic cofiltration of $\SO_{3}(\Q)$. We carry out the same study for the kernels of the reductions.  Finally, we provide a closed form, as $p$-adic series, for the logarithms of some matrices of $\SO(q,\Q)$ which allows us to approximate them by truncations.
\end{abstract}


\maketitle

\section{Introduction}\label{section:Introduction}

	In \cite{Geometry_p_adic}, the authors proved that the matrices preserving the unique (up to equivalence and scaling) anisotropic ternary quadratic form over the field $\Q_{p}$ of $p$-adic numbers form a compact group, denoted $\SO(3)_p$, which is a closed subset of $\M_{3}(\Z_{p})$; the finite quotients of this group are studied in \cite{SvampaManciniWinter,SvampaLInnocenteManciniWinter}. In these papers, the quotient modulo $p$ of $\SO(3)_p$ is described and its representations are studied, while for $k\geq 2$ only the orders of the quotients modulo $p^k$ are known, for odd $p$ \cite[Proposition~3.5]{AnielloEtAl2025}; for $p=2$, even the orders are left open there \cite[Section~5]{AnielloEtAl2025}. To our knowledge, the structure of these quotients has not been studied before. In \cite{Grimmer1,Grimmer2}, the oddness of the denominators of rational special orthogonal matrices had already been observed. In the language of coincidence site lattices, this is the fact that the coincidence index of a cubic lattice is always odd, see \cite{BaakePleasantsRehmann,Zeiner2006}. A natural question is then for which primes an analogous property holds when the standard form is replaced by an arbitrary quadratic form. While over $\Q_{p}$ there are only finitely many equivalence classes of quadratic forms of a given dimension, over $\Q$ there are infinitely many, and a form is determined up to equivalence by its local invariants (Hasse--Minkowski). The $2$-adic cofiltration of $\SO_{3}(\Q)$ was studied in \cite{BokelavadzeCaserta2017}, where some conjectures were stated on the finite groups obtained by the reductions. In this work, we answer the aforementioned question and prove the conjectures of Bokelavadze and Caserta.
	
	The paper is organized in five sections. After this Introduction, we present in \Cref{section:Preliminaries} all the notions needed to make the paper self-contained. In \Cref{section:Reduction modulo p}, we study when all the matrices of the special orthogonal group of a rational ternary form can be reduced modulo a prime $p$: this happens, for a suitable choice of the basis, exactly when the corresponding quaternion algebra ramifies at $p$, and we give explicit sufficient conditions for diagonal forms, which differ for $p$ odd and $p=2$. In \Cref{section:Cofiltration} we study the finite groups $\Xi_{j}$ arising from the reduction modulo $p^{j}$. Their inverse limit is the compact group $\SO(q,\Q_p)$, which contains $\SO(q,\Q)$ as a proper dense subgroup. For the standard form and $p=2$ we prove the statements of \cite{BokelavadzeCaserta2017} on the orders and the generators of $\Xi_{j}$, and we prove the conjectures stated there on the Sylow $2$-subgroups, by computing explicitly their lower central series. For odd $p$, we determine the orders of $\Xi_{j}$ and the structure of $\Xi_{1}$, including forms with valuations $(0,1,1)$, which are not covered by \cite{AnielloEtAl2025}. Lastly, in \Cref{section:Truncated logarithms} we give a closed form, as $p$-adic series, of the logarithms on $\SO(q,\Q)$ of the rotations about the coordinate axes and the profiniteness is used for computing them by truncations.
	

\section{Preliminaries}\label{section:Preliminaries}

	An \emph{$n$-ary quadratic form over a field $F$} is a homogeneous polynomial of degree $2$ in $n$ variables, that is,
	\begin{equation*}
		f(x_1,\dots,x_{n})=\sum_{1\leq i\leq j\leq n} a_{ij}x_{i}x_{j}
	\end{equation*}
	with $a_{ij}\in F$. If the characteristic of $F$ is not 2, then we can rewrite $f$ with symmetric coefficients $a_{ij}=a_{ji}$, for every $i,j=1,\dots,n$. Hence, we can associate with $f$ a symmetric matrix $M_{f}=(a_{ij})$ such that
	\begin{equation*}
		f(x_{1},\dots,x_{n})=(x_{1},\dots,x_{n})M_{f}(x_{1},\dots,x_{n})^{t}.
	\end{equation*}
	
	More generally, a quadratic form $q \colon V \to F$ over an $F$-vector space $V$ is defined by: $(i)$ $q(\lambda \bv)=\lambda^{2} q(\bv)$, for every $\bv\in V$ and $\lambda\in F$, and $(ii)$ the function 
	\begin{equation*}
		(\bv_{1} , \bv_{2}) \mapsto \tfrac{1}{2}\left( q(\bv_{1} + \bv_{2}) -q(\bv_{1}) -q(\bv_{2})\right),
	\end{equation*}
with $\bv_{1},\bv_{2}\in V$, is a bilinear map $b_{q}\colon V\times V \to F$. If $\operatorname{char}F\neq 2$, then every quadratic form $q$ determines a symmetric bilinear form $b_{q}$; conversely, any symmetric bilinear map $b\colon V\times V \to F$ determines a quadratic form $q_{b}(\bv):=b(\bv,\bv)$. Indeed, one can prove that $q_{b_{q}}=q$ and $b_{q_{b}}=b$.
	
	Let $V$ be of finite dimension $n$. In this case, one can further associate with $q$ an $n$-ary form over $F$ taking $f(x_{1},\dots,x_{n}):=q(\bv)$, where $\bv=\sum_{i=1}^{n} x_{i} \bw_{i}$ for a basis $\{\bw_{1},\dots, \bw_{n}  \}$ of $V$. Note that
	\begin{equation*}
		f(x_{1},\dots,x_{n})=(x_{1},\dots,x_{n})M_{b}(x_{1},\dots,x_{n})^{t},
	\end{equation*}
	where $M_{b}$ is the symmetric matrix associated with $b$ with respect to the previous fixed basis (hence, $M_{f}=M_{b}$). For any other basis $\{\bw_{1}',\dots, \bw_{n}' \}$ of $V$, the corresponding polynomial $f'$ is \emph{equivalent} to $f$ in the following sense: there exists a matrix $C\in \mathrm{GL}_{n}(F)$ such that $f(\bx)=f'(C\bx)$, where $\bx=(x_{1},\dots,x_{n})^t$ is a column vector. The matrices $M_{f}$ and $M_{f'}$ are congruent by $C$, that is, $M_{f}=C^{t}M_{f'}C$. Hence, every quadratic form corresponds to a bilinear form (and conversely) and, moreover, corresponds to an equivalence class of homogeneous polynomials of degree 2, denoted by $[f_{q}]$. Two quadratic forms $q\colon V \to F$ and $q'\colon V' \to F$ are \emph{isometric} if there exists an invertible linear map $\sigma\colon V \to V'$  such that $q'(\sigma(\bv))=q(\bv)$, for every $\bv\in V$, and they are called \emph{similar} if there is a nonzero $u \in F$ such that $q'(\sigma(\bv))=uq(\bv)$. It is well-known that every quadratic form is diagonalizable, that is, isometric to the quadratic form $a_{1}x_{1}^{2}+\dots+a_{n}x_{n}^2$, for some $a_{1},\dots, a_{n}\in F$ and we will write $\langle a_{1},\dots,a_{n}\rangle$ for this form.
	
	Let
	\begin{equation*}
		\Or(q) = \{ \sigma \colon V \to V \mid \sigma\ \text{linear bijection and}\ q\circ \sigma =q \}
	\end{equation*}
	be the \emph{orthogonal group} of $q$, that is, the group of linear invertible maps preserving the form $q$. Fixing a basis of the $F$-vector space $V$, one can identify $q$ with a symmetric matrix $A$ and a homogeneous polynomial $f$ of degree 2 such that $f(\bx)=\bx^{t}A\bx$, where $\bx$ is the $n$-tuple column of coordinates of $\bv$ with respect to the fixed basis. Consequently, any \emph{isometry} $\sigma$ is identified by a matrix $S\in \mathrm{GL}_{n}(F)$ such that $S^{t}AS=A$. Hence, the orthogonal group is isomorphic to the group of matrices
	\begin{equation*}
		\Or(A) := \{S\in \GL_n(F) \colon S^tAS=A\}.
	\end{equation*}
	If one changes the basis, the form is identified by a new matrix $B$ congruent to $A$, that is, $B=P^{t}AP$ for some $P\in\GL_{n}(F)$. Hence, the group $\Or(B)$ is canonically isomorphic to $\Or(A)$ by $R \in \Or(B) \mapsto S = P R  P^{-1}\in \Or(A)$, indeed
	\begin{align*}
		S^{t}AS  = (P R P^{-1})^t A (P R P^{-1}) 
		= (P^{-1})^{t} R^{t} B R P^{-1} =  (P^{-1})^{t} B P^{-1} = A
	\end{align*}
	and the matrix product is manifestly preserved.
	
	Note that, if $A$ is an invertible matrix, then the condition $S^tAS=A$ implies that $\det(S)=\pm 1$. The \emph{special orthogonal group} $\SO(q)$ is defined as the subgroup of $\Or(q)$ of isometries of determinant 1 (it is well defined, since the determinant of a matrix does not change under conjugation), isomorphic to the matrix group
	\begin{equation*}
		\SO(A) := \{S\in \GL_n(F) \colon S^tAS=A, \ \det(S)=1 \} = \Or(A)\cap \SL_{n}(F),
	\end{equation*}
	where $\SL_{n}(F)$ denotes as usual the group of matrices of determinant 1. Note that $\Or(\lambda A)=\Or(A)$ and $\SO(\lambda A)=\SO(A)$ for every nonzero $\lambda\in F$: similar forms have the same orthogonal group, up to the change of basis given by the similarity.
	
	\medskip
	\begin{remark}\label{remark:1_is_eigenvalue}
		Let $A$ be an invertible matrix and $S\in \SO(A)$. For any odd $n$, the matrix $S$ always admits $1$ as eigenvalue, indeed
		$$ \det(A)\det(S-I_{n}) = \det(AS-A)=\det((S^{t})^{-1}A- A)=\det((S^{t})^{-1}- I_{n})\det(A)$$
		implying that
		$$ \det(S-I_{n}) =\det(S^{-1}- I_{n})=\det(S^{-1})\det(I_{n}-S)=-\det(S-I_{n}).$$
		Clearly, for any $S\in \SO(A)$, the matrix $-S\in \Or(A) \setminus \SO(A)$ has the eigenvalue $-1$. Hence, $\Or(A)=\SO(A) \cup -\SO(A)$.
	\end{remark}
	
	\bigskip
	
	Let $F$ be a local field and $F^{\times}$ its multiplicative group.
	\begin{definition}
		Let $a,b\in F^{\times}$. The (quadratic) Hilbert symbol $(a,b)_F$ is defined by
		\begin{equation*}
			(a,b)_F:=\begin{cases}
				1	&\text{ if $aX^2+bY^2-Z^2=0$ has non-zero solutions in $F$,} \\
				-1	&\text{ otherwise.}
			\end{cases}
		\end{equation*}
	\end{definition}
	When $F$ is the field of $p$-adic numbers $\Q_{p}$, we will denote the Hilbert symbol simply by $(\cdot,\cdot)_{p}$. Let $\nu_p$ be the $p$-adic valuation of $\Q_p$.
	
	\begin{lemma}[{\cite[Chapter III, Theorem 1]{Serre1973}}]\label{lemma:HilbertSymbol_computed}
		Let $a,b\in \Q_{p}^{\times}$ and write $a=p^{\nu_{p}(a)}u_{a}$ and $b=p^{\nu_{p}(b)}u_{b}$, for $u_{a},u_{b}\in \Z_{p}^{\times}$.
		\begin{enumerate}[label=\textup{(\roman*)}]
		\item If $p$ is odd, then
		\begin{equation*}
			(a,b)_{p}=\left(\frac{-1}{p}\right)^{\nu_{p}(a)\nu_{p}(b)}\left(\frac{u_{a}}{p}\right)^{\nu_{p}(b)}\left(\frac{u_{b}}{p}\right)^{\nu_{p}(a)},
		\end{equation*}
		where $\left( \frac{x}{p} \right)$ denotes the Legendre symbol.
		\item If $p=2$, then
		\begin{equation*}
			(a,b)_{2}=(-1)^{\varepsilon(u_{a})\varepsilon(u_{b})+\nu_{2}(a)\omega(u_{b})+\nu_{2}(b)\omega(u_{a})},
		\end{equation*}
		where $\varepsilon(u)\equiv \frac{u-1}{2}$ and $\omega(u)\equiv\frac{u^{2}-1}{8}$ modulo $2$.
		\end{enumerate}
	\end{lemma}
	
	\Cref{lemma:HilbertSymbol_computed} completely determines the Hilbert symbol; see also \cite[Chapter V, Theorem 3.6]{Neukirch1999}.
	
	\smallskip
	
	Let $F$ be a field of characteristic different from $2$ and let $q=\langle a,b,c\rangle$ be a non-degenerate ternary form over $F$. Multiplying $q$ by $abc$ and replacing $x,y$ by $x/a$, $y/b$, we obtain the form
	\begin{equation*}
		q'(x,y,z)=bc\,x^{2}+ac\,y^{2}+abc^{2}z^{2},
	\end{equation*}
	that is, $D^{t}A'D=abc\,A$ with $A=\diag(a,b,c)$, $A'=\diag(bc,ac,abc^{2})$ and $D=\diag(a,b,1)$. Hence $q$ is similar to $q'$ over $F$ itself and
	\begin{equation}\label{eq:conjugation_by_D}
		\SO(q,F)=D^{-1}\,\SO(q',F)\,D.
	\end{equation}
	The form $q'$ is the restriction to the subspace of pure quaternions of the reduced norm of the quaternion algebra
	\begin{equation*}
			\left(\frac{-bc,-ac}{F}\right) = \left\{ h = w+x \bi + y \bj +z \bk \  \Bigg\vert \ \begin{aligned}
				&w,x,y,z\in F,\ \bi^2=-bc,\\
				&\bj^2=-ac,\ \bk=\bi\bj=-\bj\bi
			\end{aligned} \right\}.
	\end{equation*}
	
	For a quaternion algebra $\mathcal{A}=\quat{a}{b}{F}$, with norm form $-ax^{2}-by^{2}+abz^{2}$ on the pure quaternions, every element $u\in\mathcal{A}^{\times}$ acts on the pure quaternions by conjugation, preserving the norm, and this gives an isomorphism
	\begin{equation}\label{eq:quaternions_mod_scalars}
		\mathcal{A}^{\times}/F^{\times}\xrightarrow{\ \sim\ }\SO(q,F),
	\end{equation}
	see \cite{Cremona} or \cite[Section 4.5]{VoightQuaternion}, cf. \Cref{subsection:Representation via quaternions} below. Under \eqref{eq:quaternions_mod_scalars}, the reduced norm $\nrd$ induces the \emph{spinor norm}
	\begin{equation*}
		\theta\colon \SO(q,F)\to F^{\times}/(F^{\times})^{2},\qquad \theta(u \bmod F^{\times})=\nrd(u)\bmod (F^{\times})^{2},
	\end{equation*}
	and the image of the group $\mathcal{A}^{1}$ of the elements of norm $1$ is the kernel of $\theta$. In particular, $\mathcal{A}^{1}/\{\pm 1\}\cong \SO(q,F)$ holds only when every norm is a square, as it happens for the Hamilton quaternions over $\R$, but not over $\Q$ or $\Q_{p}$.
	
	\bigskip
	
	It turns out that a quaternion algebra $\mathcal{A}=\left(\frac{a,b}{\Q}\right)$ \emph{ramifies} at $p$ (that is, the quaternion algebra $\mathcal{A}\otimes_{\Q} \Q_{p} = \left( \frac{a,b}{\Q_{p}}\right)$ is a division algebra) if and only if $(a,b)_{p}=-1$ if and only if the form $-ax^{2}-by^{2}+abz^{2}$ is an anisotropic form over $\Q_{p}$. For a diagonal form this reads: $\langle a,b,c\rangle$ is anisotropic over $\Q_{p}$ if and only if $(-bc,-ac)_{p}=-1$. Denoting by $\Ram(\mathcal{A})$ the set of primes (including the \emph{infinity prime} $\infty$) at which $\mathcal{A}$ is ramified, called the \emph{ramification set} of $\mathcal{A}$, it is well known that $\Ram(\mathcal{A})$ has even cardinality and the elements of $\Ram(\mathcal{A})$ are to be found in the primes dividing $2ab$ and $\infty$. In particular, it follows by \Cref{lemma:HilbertSymbol_computed}\,(i) that for nonzero squarefree integers $a,b$ and an odd prime $p$, the Hilbert symbol $(a,b)_p$ is not 1 if and only if, up to exchanging $a$ and $b$, one of the following cases occurs:
	\begin{itemize}
		\item[(I)] $p\not\vert\ a$, $p\mid b$ and $a$ is a nonsquare modulo $p$;\quad or
		\item[(II)] $p \mid a$, $p\mid b$ and $-ab/p^{2}$ is a nonsquare modulo $p$.
	\end{itemize}

	\begin{remark}
	    The norm form of a quaternion algebra defines a quadratic form. Conversely, the quaternion algebra associated with a nondegenerate ternary quadratic form can be seen functorially as the even Clifford algebra. In particular, if $q=\langle a,b,c\rangle$ is a nondegenerate form with $a,b,c\in\Z$, then
	    \begin{equation*}
	    	\Cl^{0}(q)\cong \left( \frac{-ab,-bc}{\Q}\right)\cong \left( \frac{-bc,-ac}{\Q}\right),
	    \end{equation*}
	    which has norm form similar to $q$. Conversely, if $q$ is the norm form of $\mathcal{A}=\left( \frac{a,b}{\Q}\right)$ on the pure quaternions, then $\Cl^{0}(q)\cong \mathcal{A}$.
	    Note that the even Clifford algebra functor $\Cl^{0}(-)$ does not define an equivalence of categories because it does not need to be faithful. See \cite[Sections 5.3 and 5.6]{VoightQuaternion}.
	\end{remark}

\section{Reduction modulo $p$}\label{section:Reduction modulo p}

	In this section, we relate the ramification set of a quaternion algebra with the possibility of reducing modulo a prime every matrix of the special orthogonal group of the corresponding norm form. We write
	\begin{equation*}
		\Zloc=\left\{\tfrac{m}{n}\in\Q \colon p\not\vert\ n\right\}=\Q\cap\Z_{p}
	\end{equation*}
	for the localization of $\Z$ at $(p)$. A vector $\bw\in\Z_{p}^{3}$ is called \emph{primitive} if at least one of its coordinates is a unit.
	
	\begin{lemma}\label{lemma:primitive_vectors}
		Let $p$ be an odd prime and let $q=\langle a,b,c\rangle$ with $a,b,c\in\Zloc\setminus\{0\}$ and $\nu_{p}(a),\nu_{p}(b),\nu_{p}(c)\in\{0,1\}$. If $q$ is anisotropic over $\Q_{p}$, then
		\begin{equation*}
			\nu_{p}(q(\bw))\leq 1 \qquad \text{for every primitive } \bw\in\Z_{p}^{3}.
		\end{equation*}
	\end{lemma}
	\begin{proof}
		Collecting the coefficients of valuation $0$ and those of valuation $1$, we write $q=q_{0}\perp p\,q_{1}$, where $q_{0}$ and $q_{1}$ are diagonal forms with unit coefficients, of ranks $r_{0}$ and $r_{1}=3-r_{0}$, and accordingly $\bw=(\bw_{0}, \bw_{1})\in \Z_{p}^{r_{0}}\times \Z_{p}^{r_{1}}$. Both $q_{0}$ and $q_{1}$ are anisotropic over $\Q_{p}$.
	
		We claim that $q_{0}$ and $q_{1}$ have no nontrivial zero modulo $p$. A diagonal form of rank $3$ with unit coefficients has a nontrivial zero modulo $p$ by the Chevalley--Warning theorem, and this zero lifts to $\Z_{p}$ by Hensel's lemma, since $p$ is odd. Hence $r_{0},r_{1}\in\{1,2\}$. 
		For rank $1$ the claim is obvious. For rank $2$, a nontrivial zero of $ux^{2}+vy^{2}$ modulo $p$ shows that $-v/u$ is a square modulo $p$, hence a square in $\Z_{p}$, and then $ux^{2}+vy^{2}$ is isotropic over $\Q_{p}$, a contradiction.
	
		Now let $\bw$ be primitive. If $\bw_{0}\not\equiv 0 \pmod p$, then $q(\bw)\equiv q_{0}(\bw_{0})\not\equiv 0\pmod p$ and $\nu_{p}(q(\bw))=0$. Otherwise $\bw_{0}\in p\Z_{p}^{r_{0}}$, thus $q_{0}(\bw_{0})\in p^{2}\Z_{p}$ and $\bw_{1}$ is primitive; then $q_{1}(\bw_{1})\not\equiv 0 \pmod p$ and $\nu_{p}(q(\bw))=\nu_{p}(p\,q_{1}(\bw_{1}))=1$.
	\end{proof}
	
	\begin{theorem}\label{theorem:integral}
		Let $p$ be an odd prime and let $q=\langle a,b,c\rangle$ with $a,b,c\in\Zloc\setminus\{0\}$ and $\nu_{p}(a),\nu_{p}(b),\nu_{p}(c)\in\{0,1\}$. If $(-bc,-ac)_p=-1$, then
		\begin{equation*}
			\Or(q,\Q_{p})\subset \GL_{3}(\Z_{p}).
		\end{equation*}
		In particular, all the entries of a matrix of $\SO(q,\Q)$ have denominators not divisible by $p$, that is,
		\begin{equation*}
			\SO(q,\Q)\subset \M_3(\Q\cap \Z_p)=\M_3(\Zloc).
		\end{equation*}
	\end{theorem}
	\begin{proof}
		The hypothesis means that $q$ is anisotropic over $\Q_{p}$. Let $S\in\Or(q,\Q_{p})$ and let $\bv=S\be_{j}$ be a column of $S$ with $j=1,2,3$. Then $q(\bv)=q(\be_{j})\in\{a,b,c\}\subset\Z_{p}$. If $\bv\notin\Z_{p}^{3}$, write $\bv=p^{-k}\bw$ with $k\geq 1$ and $\bw \in \Z_{p}^{3}$ primitive. By \Cref{lemma:primitive_vectors},
		\begin{equation*}
			\nu_{p}(q(\bv))=\nu_{p}(q(\bw))-2k\leq 1-2k<0
		\end{equation*}
		is a contradiction. Hence $S\in\M_{3}(\Z_{p})$, and $S\in\GL_{3}(\Z_{p})$  since $\det(S)=\pm 1 $.
	\end{proof}

	\begin{remark}
		\Cref{theorem:integral} is a special case of the classical \Cref{proposition:maximal_lattice} below: its proof shows that, under the stated conditions on the coefficients, the maximal lattice $\{ \bv\colon q(\bv)\in\Z_{p}\}$ is exactly $\Z_{p}^{3}$. For the normal forms of \cite[Section~2]{Geometry_p_adic}, namely $\diag(1, -v, p)$ with $v$ a nonsquare unit for $p$ odd and the standard form for $p=2$, the inclusion $\SO(q,\Q_{p})\subset\mathrm{SL}_{3}(\Z_{p})$ is \cite[Theorem~5]{Geometry_p_adic}.
	\end{remark}
	
	\begin{corollary}\label{corollary:norm_form}
		Let $p$ be an odd prime and let $q(x,y,z)=-a x^2-b y^2+ab z^2$ be the norm form of the quaternion algebra $\mathcal{A}=\left(\frac{a,b}{\Q}\right)$, for nonzero $a,b\in \Z$ with $\nu_{p}(a)\leq \nu_{p}(b) \leq 1$. If $\mathcal{A}$ ramifies at $p$, then $\SO(q,\Q)\subset \M_3(\Zloc)$.
	\end{corollary}
	\begin{proof}
		The form $q$ is anisotropic over $\Q_{p}$ and $(a,b)_{p}=-1$. By \Cref{lemma:HilbertSymbol_computed}\,(i), the case $\nu_{p}(a)=\nu_{p}(b)=0$ does not occur. If $\nu_{p}(a)=0$ and $\nu_{p}(b)=1$, then the coefficients of $q$ have valuations $(0,1,1)$ and \Cref{theorem:integral} applies. If $\nu_{p}(a)=\nu_{p}(b)=1$, then $q=p\,q'$ where $q'$ has coefficients of valuations $(0,0,1)$, and $\SO(q)=\SO(q')$.
	\end{proof}
	
	\begin{proposition}\label{proposition:p_equal_2}
		Let $a,b,c$ be odd integers and $q=\langle a,b,c\rangle$. Then $q$ is anisotropic over $\Q_{2}$ if and only if $a\equiv b\equiv c \pmod 4$. In this case
		\begin{equation*}
			\Or(q,\Q_{2})\subset\GL_{3}(\Z_{2}), \qquad \text{and in particular} \qquad \SO(q,\Q)\subset\M_{3}\!\left(\Z_{(2)}\right).
		\end{equation*}
	\end{proposition}
	\begin{proof}
		The form $q$ is anisotropic over $\Q_{2}$ if and only if $(-bc,-ac)_{2}=-1$. For odd integers $u,v$ we have $(u,v)_{2}=(-1)^{\varepsilon(u)\varepsilon(v)}$ by \Cref{lemma:HilbertSymbol_computed}\,(ii), so the condition is $-bc\equiv -ac\equiv 3 \pmod 4$, that is, $a\equiv b\equiv c\pmod 4$.
	
		Assume this and let $\bw\in\Z_{2}^{3}$ be primitive, with exactly $r\in\{1,2,3\}$ odd coordinates. Since a square is $1$ or $0$ modulo $4$ according to whether its base is odd or even, $q(\bw)$ is congruent modulo $4$ to the sum of $r$ of the coefficients, that is, to $ra$. Hence $q(\bw)$ is odd for $r=1,3$ and $q(\bw)\equiv 2\pmod 4$ for $r=2$. In any case $\nu_{2}(q(\bw))\leq 1$ and now the claim follows as in the proof of \Cref{theorem:integral}.
	\end{proof}
	
	\begin{remark}\label{remark:counterexamples_p_equal_2}
		For $p=2$ the hypothesis that the valuations of $a,b,c$ are in $\{0,1\}$ of \Cref{theorem:integral} is not sufficient. The form $q=x^{2}+y^{2}+2z^{2}$ is anisotropic over $\Q_{2}$, because $(-2,-2)_{2}=-1$, but for $\bw=(1,1,1)$ we have $q(\bw)=4$, and
		the rotation by $\pi$ about $\bw$ is
		\begin{equation*}
			\begin{pmatrix}
				-\frac{1}{2} & \frac{1}{2} & 1 \\[2pt]
				\frac{1}{2} & -\frac{1}{2} & 1 \\[2pt]
				\frac{1}{2} & \frac{1}{2} & 0
			\end{pmatrix}\in\SO(q,\Q).
		\end{equation*}
		Similarly, for $q'=x^{2}+2y^{2}+2z^{2}$ and $\bw=(2,1,1)$ one finds
		\begin{equation*}
			\begin{pmatrix}
				0 & 1 & 1 \\[2pt]
				\frac{1}{2} & -\frac{1}{2} & \frac{1}{2} \\[2pt]
				\frac{1}{2} & \frac{1}{2} & -\frac{1}{2}
			\end{pmatrix}\in\SO(q',\Q).
		\end{equation*}
		A computer search shows that the same happens for each of the $192$ diagonal forms, anisotropic over $\Q_{2}$, whose coefficients have odd part in $\{1,3,5,7\}$ and $2$-adic valuations in $\{0,1\}$, not all equal: in every case there is a rational rotation with an even denominator.
	\end{remark}
	
	\begin{remark}\label{remark:not-invariant_changing_by_equivalence}
		It is essential to remark that the property of \Cref{theorem:integral} is not invariant under equivalence of the form. Let $q(x,y,z)=4x^2+3y^2+12z^2$ be the norm form of the quaternion algebra $\left(\frac{-4,-3}{\Q}\right)$ on the pure quaternions. The Hilbert symbol $(-4,-3)_{p}=(-1,-3)_{p}$ is equal to $1$ for $p=2$ and $-1$ for $p=3$ (since $-4$ is not a square modulo 3), cf. \Cref{example:4-3-12}. Hence, the ramification set is $\{3, \infty\}$ and the form $q$ satisfies the hypothesis of \Cref{theorem:integral} for $p=3$. The form $q'(x,y,z)=4x^{2} + 27 y^{2} + 108 z^{2}$, which is the norm form of $\left( \frac{-4,-27}{\Q} \right)$, is manifestly equivalent to $q$ but
		\begin{equation*}
			\underbrace{\left(\begin{matrix}
				\frac{-1}{2} & \frac{9}{5} & \frac{27}{10} \\
				0 & \frac{-3}{5} & \frac{8}{5} \\
				\frac{1}{6} & \frac{1}{5} & \frac{3}{10}
			\end{matrix}\right)}_{\text{preserves $q'$}} =
			\left(\begin{matrix}
				1 & 0 & 0 \\
				0 & 3 & 0 \\
				0 & 0 & 3
			\end{matrix}\right)^{-1}
		\underbrace{\left(\begin{matrix}
				\frac{-1}{2} & \frac{3}{5} & \frac{9}{10} \\
				0 & \frac{-3}{5} & \frac{8}{5} \\
				\frac{1}{2} & \frac{1}{5} & \frac{3}{10}
			\end{matrix}\right)}_{\text{preserves $q$}}
		\left(\begin{matrix}
			1 & 0 & 0 \\
			0 & 3 & 0 \\
			0 & 0 & 3
		\end{matrix}\right)
		\end{equation*}
		does not satisfy the thesis.
	\end{remark}
	
	The dependence on the basis is explained by the following classical fact, which also gives the general statement behind \Cref{theorem:integral} and \Cref{proposition:p_equal_2}.
	
	\begin{proposition}[{\cite[\S 82H, 91A, 91 B]{OMeara1963}, \cite[Chapter 13]{VoightQuaternion}}]\label{proposition:maximal_lattice}
		Let $F$ be a finite extension of $\Q_{p}$ with ring of integers $\mathcal{O}$ and uniformizer $\varpi$, and let $(V,q)$ be an anisotropic quadratic space over $F$. Then
		\begin{equation*}
			L:=\{ \bv \in V \colon q(\bv) \in \mathcal{O}\}
		\end{equation*}
		is an $\mathcal{O}$-lattice in $V$, and it is stable under $\Or(V,q)$. Consequently, $\Or(V,q)$ is compact and, for every basis of $V$, there exists an integer $N\geq 0$ such that $\varpi^{N}S$ has entries in $\mathcal{O}$ for every $S\in\Or(V,q)$.
		
		One can take $N=0$ if and only if the $\mathcal{O}$-span of the basis is stable under $\Or(V,q)$, for instance when it coincides with $L$.
	\end{proposition}
	
	In the situation of \Cref{theorem:integral} and of \Cref{proposition:p_equal_2}, the proofs show precisely that $L=\Z_{p}^{3}$: a vector $\bv\notin\Z_{p}^{3}$ has $q(\bv)\notin\Z_{p}$. In \Cref{remark:not-invariant_changing_by_equivalence}, the lattice $L$ of $q'$ is spanned by $\be_{1},\frac{1}{3}\be_{2},\frac{1}{3}\be_{3}$.
	
	\begin{corollary}\label{corollary:bound}
		Let $p$ be an odd prime and let $q(x,y,z)=-a x^2-b y^2+ab z^2$ be the norm form of the quaternion algebra $\mathcal{A}=\left(\frac{a,b}{\Q}\right)$, for nonzero $a,b\in \Z$ with $\nu_{p}(a)\leq \nu_{p}(b)$. If $\mathcal{A}$ ramifies at $p$, then all the entries of a matrix of $\SO(q,\Q)$ have $p$-adic valuation greater than or equal to $-\lfloor \nu_{p}(b)/2\rfloor$.
	\end{corollary}
	\begin{proof}
		Let $a=p^{\nu_{a}}u_{a}$, $b=p^{\nu_{b}}u_{b}$ for $u_{a},u_{b}\in\Z$ relatively prime to $p$, where $\nu_{a}=\nu_{p}(a)$ and $\nu_{b}=\nu_{p}(b)$. If $\nu_{a}$ and $\nu_{b}$ were both even, then $\mathcal{A}\cong\quat{u_{a}}{u_{b}}{\Q}$ would be unramified at $p$; so three cases remain. In each of them we give a diagonal matrix $D=\diag(p^{\varepsilon_{1}},p^{\varepsilon_{2}},p^{\varepsilon_{3}})$ and a form $\bar q$ with matrix $\bar A$, satisfying the hypotheses of \Cref{theorem:integral}, such that $\diag(-a,-b,ab)=\lambda\, D^{t}\bar A D$ with $\lambda\in\{1,p\}$:
		\begin{center}
			\renewcommand{\arraystretch}{1.3}
			\begin{tabular}{c|c|c|c|c}
				$\nu_{a}$ & $\nu_{b}$ & $\bar A$ & $\lambda$ & $(\varepsilon_{1},\varepsilon_{2},\varepsilon_{3})$\\
				\hline
				even & odd & $\diag(-u_{a},-pu_{b}, \ pu_{a}u_{b})$ & $1$ & $\left(\frac{\nu_{a}}{2},\frac{\nu_{b}-1}{2},\frac{\nu_{a}+\nu_{b}-1}{2}\right)$\\
				odd & odd & $\diag(-u_{a},-u_{b},\ pu_{a}u_{b})$ & $p$ & $\left(\frac{\nu_{a}-1}{2},\frac{\nu_{b}-1}{2},\frac{\nu_{a}+\nu_{b}-2}{2}\right)$\\
				odd & even & $\diag(-pu_{a},-u_{b}, \ pu_{a}u_{b})$ & $1$ & $\left(\frac{\nu_{a}-1}{2},\frac{\nu_{b}}{2},\frac{\nu_{a}+\nu_{b}-1}{2}\right)$\\
			\end{tabular}
		\end{center}
		In all cases $\varepsilon_{3}=\varepsilon_{1}+\varepsilon_{2}$ and $\max(\varepsilon_{1},\varepsilon_{2})=\varepsilon_{2}=\lfloor\nu_{b}/2\rfloor$, because $\nu_{a}\leq\nu_{b}$. If $R=(r_{ij})\in\SO(q,\Q)$, then $S=DRD^{-1}=(s_{ij})\in\SO(\bar q,\Q)$ has entries in $\Zloc$ by \Cref{theorem:integral}, and $r_{ij}=p^{\varepsilon_{j}-\varepsilon_{i}}s_{ij}$ for $i,j\in\{1,2,3\}$. Since $\varepsilon_{j}-\varepsilon_{i}\geq \min(\varepsilon_{1},\varepsilon_{2})-\varepsilon_{3}=-\max(\varepsilon_{1},\varepsilon_{2})$, the claim follows.
	\end{proof}
	
	The bound is attained: in \Cref{remark:not-invariant_changing_by_equivalence} we have $a=-4$, $b=-27$, $p=3$, $\lfloor\nu_{3}(b)/2\rfloor=1$, and the displayed matrix has the entry $\frac{1}{6}$.

\section{Cofiltration}\label{section:Cofiltration}

	In the previous section, we have established for which primes $p$ all the special orthogonal matrices preserving a quadratic form can be reduced modulo $p$. We study now what we obtain after the reduction.
	
	\subsection{Representation via quaternions}\label{subsection:Representation via quaternions}
	
		In \cite{Cremona}, an integer parametrization of the matrices of $\SO_{3}(\Q)$ is provided, obtained by letting the rational quaternions act by conjugation on the subspace of pure quaternions. In the following, we give the analogous parametrization of the group $\SO(q)$, where $q$ is the norm form of a quaternion algebra over $\Q$.
		
		\medskip
		Let $\mathcal{A}=\left( \frac{a,b}{\Q} \right)$ be the rational quaternion algebra defined by the relations $\bi^2=a$, $\bj^2=b$ and $\bk=\bi\bj=-\bj\bi$. Let us identify the quaternions $\bi,\bj,\bk$ with the following matrices
		\begin{equation*}
		    \textbf{I}=\begin{pmatrix}
		        0 & a & 0 & 0 \\
		        1 & 0 & 0 & 0 \\
		        0 & 0 & 0 & -a \\
		        0 & 0 & -1 & 0
		    \end{pmatrix}, \quad \textbf{J} =\begin{pmatrix}
		       0 & 0 & b & 0 \\
		       0 & 0 & 0 & b \\
		       1 & 0 & 0 & 0 \\
		       0 & 1 & 0 & 0
		    \end{pmatrix}, \quad \textbf{K} = \begin{pmatrix}
		        0 & 0 & 0 & ab \\
		        0 & 0 & b & 0 \\
		        0 & -a & 0 & 0 \\
		        -1 & 0 & 0 & 0
		    \end{pmatrix},
		\end{equation*}
		and, consequently, a rational quaternion $u=m+n\bi+s\bj+t\bk$ with the matrix
		\begin{equation*}
		    \textbf{U} = \begin{pmatrix}
		        m & an & bs & abt \\
		        n & m & bt & bs \\
		        s & -at & m & -an \\
		        -t & s & -n & m
		    \end{pmatrix},
		\end{equation*}
		whose determinant is $\det(\textbf{U})=(m^2-an^2-bs^2+abt^2)^2=\nrd(u)^{2}$.
		
		Let $q(x,y,z)=-ax^{2}-by^{2}+ab z^{2}$ be the norm form of the quaternion algebra $\mathcal{A}$ on the pure quaternions. A matrix of $\SO(q)$ corresponds to an isometry of the vector space of pure quaternions $\operatorname{span}_{\Q} \{ \bi, \bj, \bk\}$. The latter is determined by conjugation of the basis $\{ \bi, \bj, \bk\}$ with a quaternion $u$ such that $\nrd(u)\neq 0$, that is, by the matrix products
		\begin{align*}
			\textbf{U}^{-1}\textbf{I}\textbf{U} = & \frac{1}{\nrd(u)} \left(\begin{smallmatrix}
				0 &  {a m^2-a^2 n^2+a b s^2-a^2 b t^2} &  {-2 a b n s+2 a b m t}  &  {2 a b m s-2 a^2 b n t}  \\
			    {m^2-a n^2+b s^2-a b t^2} & 0 & {2 b m s-2 a b n t}  &  {-2 a b n s+2 a b m t}  \\
			    {-2 a n s+2 a m t}	&	{-2 a m s+2 a^2 n t} 	&	0	&  {-a m^2+a^2 n^2-a b s^2+a^2 b t^2}  \\
			    {-2 m s+2 a n t}	&	{-2 a n s+2 a m t}	&  {-m^2+a n^2-b s^2+a b t^2}  &	0
			\end{smallmatrix}\right), \\
			\textbf{U}^{-1}\textbf{J}\textbf{U} = &  \frac{1}{\nrd(u)} \left(\begin{smallmatrix}
			    0 &  {-2 a b n s-2 a b m t} & {b m^2+a b n^2-b^2 s^2-a b^2 t^2} & {-2 a b m n-2 a b^2 s t} \\
			    {-2 b n s-2 b m t} & 0 & {-2 b m n-2 b^2 s t} & {b m^2+a b n^2-b^2 s^2-a b^2 t^2} \\
			    {m^2+a n^2-b s^2-a b t^2}  &  {2 a m n+2 a b s t}  & 0 &  {2 a b n s+2 a b m t} \\
			    {2 m n+2 b s t} & {m^2+a n^2-b s^2-a b t^2} & {2 b n s+2 b m t} & 0
			\end{smallmatrix}\right), \\
			\textbf{U}^{-1}\textbf{K}\textbf{U} = & \frac{1}{\nrd(u)} \left(\begin{smallmatrix}
		    	0 &  {2 a b m s+2 a^2 b n t}  &  {-2 a b m n+2 a b^2 s t}  &  {a b m^2+a^2 b n^2+a b^2 s^2+a^2 b^2 t^2}  \\
		     	{2 b m s+2 a b n t}  & 0 &  {b m^2+a b n^2+b^2 s^2+a b^2 t^2}  &  {-2 a b m n+2 a b^2 s t}  \\
		     	{-2 a m n+2 a b s t}  &  {-a m^2-a^2 n^2-a b s^2-a^2 b t^2}  & 0 &  {-2 a b m s-2 a^2 b n t}  \\
		     	{-m^2-a n^2-b s^2-a b t^2}  &  {-2 a m n+2 a b s t}  &  {-2 b m s-2 a b n t}  & 0
			\end{smallmatrix}\right).
		\end{align*}

		Thus, writing their coordinates in columns, the matrix  associated with the isometry $h\mapsto u^{-1}hu$ is
		\begin{scriptsize}
		    \begin{equation}\label{eq:int_par_SO}
			M(u) = \frac{1}{m^2-a n^2 -b  s^2 +a b t^2} \left(\begin{matrix}
				m^2-a n^2+b  s^2-a b t^2 & -2 b n  s-2 b m t & 2 b m  s+2 a b n t \\
				-2 a n  s+2 a m t & m^2+a n^2-b  s^2-a b t^2 & -2 a m n+2 a b  s t \\
				2 m  s-2 a n t & -2 m n-2 b  s t & m^2+a n^2+b  s^2+a b t^2
			\end{matrix}\right)
		\end{equation}
		\end{scriptsize}
		where $m,n,s,t\in \Z$ and $m^2-a n^2 -b  s^2 +a b t^2\neq 0$ (when $\mathcal{A}$ is a division algebra: not all zero). By \eqref{eq:quaternions_mod_scalars}, every matrix of $\SO(q,\Q)$ is of this form, and the same formula with $(m,n,s,t)\in F^{4}$ describes $\SO(q,F)$ for every field $F\supseteq\Q$.
		
		\bigskip
		
		Let now $q=\langle a,b,c\rangle$ be an arbitrary non-degenerate diagonal form over $\Q$. By \eqref{eq:conjugation_by_D}, $\SO(q)=D^{-1}\SO(q')D$ with $D=\diag(a,b,1)$ and $q'=\langle bc,ac,abc^{2}\rangle$, the norm form of the quaternion algebra defined by $\bi^2=-bc$ and $\bj^2=-ac$. Therefore, putting $\delta=m^2+bc n^2+a c s^2+a b c^2t^2$, we can provide the following representation of the special orthogonal group
		\begin{equation*}
			\SO(q,\Q) = \left \{ D^{-1}M_{(m,n,s,t)}D \mid  m,n,s,t\in\Z,\ \delta\neq 0 \right \},
		\end{equation*}
		where
		\begin{equation*}
			M_{(m,n,s,t)} = \begin{scriptsize}
				\tfrac{1}{\delta}\left(\begin{matrix}
					m^2+b c n^2-a c s^2-a b c^2 t^2 & 2 a c t m+2 a c n s & 2 a b c^2 t n-2 a c m s \\
					-2 b c t m+2 b c n s & m^2-b c n^2+a c s^2-a b c^2 t^2 & 2 b c m n+2 a b c^2 t s \\
					2 b c t n+2 m s & -2 m n+2 a c t s & m^2-b c n^2-a c s^2+a b c^2 t^2
				\end{matrix}\right)
			\end{scriptsize}
		\end{equation*}
		is a matrix of $\SO(q')$.
		
		\begin{remark}\label{remark:SOleft_SOright}
			It is necessary to note that when the quadratic form is the standard one, given by the dot product, the classical group $\SO_{3}(\Q)$ is defined by the condition $X^tX=I_3$, as well as by the condition $XX^t=I_3$. The equivalence of these two conditions is not true for a different form: the matrices satisfying $X^tAX=A$ are not necessarily matrices satisfying $XAX^t=A$. In fact, we have two different groups of matrices
			\begin{equation*}
				\SO_{l}(A)=\{ S \in\SL_3(\Q)\colon S^tAS=A\}
			\end{equation*}
			and
			\begin{equation*}
				\SO_{r}(A)=\{S\in\SL_3(\Q)\colon SAS^t=A\}.
			\end{equation*}
			The map $S\mapsto (S^t)^{-1}$ defines an isomorphism between $\SO_{r}(A)$ and $\SO_{l}(A)$. Indeed, it is the composition of two anti-isomorphisms $S\mapsto S^{-1}$ and $S\mapsto S^t$ and it is straightforward to prove that $(S^t)^{-1}\in \SO_{r}(A)$ if $S \in \SO_{l}(A)$, and conversely; moreover, if $A$ is invertible, $\SO_{r}(A)=\SO_{l}(A^{-1})$. For the rest of this paper when we refer to the special orthogonal group of a quadratic form (respectively, of a matrix) we will consider only the left one.
		\end{remark}

	\subsection{Density and the converse}\label{section:Density}

		The parametrization \eqref{eq:int_par_SO} gives at once the following density statement, which is a special case of weak approximation for the group $\SO(q)$.
		
		\begin{lemma}\label{lemma:density}
			Let $q$ be a non-degenerate ternary quadratic form over $\Q$ and let $p$ be a prime. Then $\SO(q,\Q)$ is dense in $\SO(q,\Q_{p})$ with respect to the $p$-adic topology of $\M_{3}(\Q_{p})$.
		\end{lemma}
		\begin{proof}
			Diagonalizing $q$ and \eqref{eq:conjugation_by_D}, we may assume that $q$ is the norm form of $\mathcal{A}=\quat{a}{b}{\Q}$. Let $\mathcal{U}=\{u\in\Q_{p}^{4}\colon \nrd(u)\neq 0\}$, an open subset of $\Q_{p}^{4}$. By \eqref{eq:quaternions_mod_scalars} over $\Q_{p}$, the map $M\colon\mathcal{U}\to\SO(q,\Q_{p})$ of \eqref{eq:int_par_SO} is surjective, and it is continuous because its entries are rational functions with denominator $\nrd(u)$. Since $\Q^{4}\cap\mathcal{U}$ is dense in $\mathcal{U}$ and $M(\Q^{4}\cap\mathcal{U})=\SO(q,\Q)$, the claim follows.
		\end{proof}
		
		\begin{theorem}\label{theorem:iff}
			Let $q$ be a non-degenerate ternary quadratic form over $\Q$, with matrix $A$ in a fixed basis, let $\mathcal{A}_{q}$ be its quaternion algebra and let $p$ be a prime. The following are equivalent:
			\begin{enumerate}[label=\textup{(\roman*)}]
				\item $p\in\Ram(\mathcal{A}_{q})$;
				\item $q$ is anisotropic over $\Q_{p}$;
				\item the denominators of $\SO(A,\Q)$ are bounded at $p$, that is, there is $N\geq 0$ such that $p^{N}\SO(A,\Q)\subset\M_{3}(\Zloc)$.
			\end{enumerate}
		\end{theorem}
		\begin{proof}
			The equivalence of (i) and (ii) has been recalled in \Cref{section:Preliminaries}, and (ii) implies (iii) by \Cref{proposition:maximal_lattice}. Assume that $q$ is isotropic over $\Q_{p}$. In a suitable basis of $\Q_{p}^{3}$, the form is $2xy+dz^{2}$, and the maps $(x,y,z)\mapsto(\tau x,\tau^{-1}y,z)$, $\tau\in\Q_{p}^{\times}$, belong to $\SO(q,\Q_{p})$. Hence $\SO(A,\Q_{p})$ is an unbounded subset of $\M_{3}(\Q_{p})$ and if (iii) held, then $\SO(A,\Q)$ would be contained in the closed bounded set $p^{-N}\M_{3}(\Z_{p})$, and so would its closure, which is $\SO(A,\Q_{p})$ by \Cref{lemma:density}. This leads to a contradiction.
		\end{proof}
		
		For the standard form and an odd prime $p$, the failure of (iii) is shown in \cite{BokelavadzeCaserta2017} by the explicit rotations of denominator $p$ associated with the quaternions of norm $p$. The following result identifies, up to a conjugation, the inverse limit with the group $\SO(3)_{p}$ of \cite{Geometry_p_adic}: the reductions of $\SO(q,\Q)$ and $\SO(q,\Q_p)$ modulo $p^{j}$ are the same.
		
		\begin{corollary}\label{corollary:inverse_limit}
			Assume that $G:=\SO(q,\Q_{p})\subset\GL_{3}(\Z_{p})$ as in \Cref{theorem:integral} or in \Cref{proposition:p_equal_2}. For $j\geq 1$, let
			\begin{equation*}
				\pi_{j}\colon\GL_{3}(\Z_{p})\to\GL_{3}(\Z/p^{j}\Z)
			\end{equation*}
			be the reduction modulo $p^{j}$, let $G(j):=G\cap\ker\pi_{j}$ and $\Xi_{j}:=\pi_{j}(\SO(q,\Q))$. Then
			\begin{equation*}
				\Xi_{j}=\pi_{j}(G)\cong G/G(j) \qquad \text{and} \qquad \varprojlim_{j}\,\Xi_{j}\cong G.
			\end{equation*}
			Thus $G$ is a profinite group, and $\SO(q,\Q)$ is a countable dense, hence proper, subgroup of it.
		\end{corollary}
		\begin{proof}
			The group $G$ is closed in the compact group $\GL_{3}(\Z_{p})$, and the subgroups $G(j)$ are open in $G$ with trivial intersection. Thus $G\cong\varprojlim G/G(j)$. Every coset $gG(j)$ is open in $G$, so it contains an element of $\SO(q,\Q)$ by \Cref{lemma:density} and therefore $\pi_{j}(\SO(q,\Q))=\pi_{j}(G)$. Finally, $G$ is uncountable.
		\end{proof}
	
		\begin{remark}
			For the normal form $\diag(1,-v,p)$ of \cite{Geometry_p_adic} (and for the standard form when $p=2$), the isomorphism $\varprojlim_{j}\Xi_{j}\cong G$ is \cite[Theorem~3.1]{AnielloEtAl2025}, see also \cite[Section~III]{SvampaManciniWinter}. \Cref{corollary:inverse_limit} extends it to every form as in \Cref{theorem:integral} or \Cref{proposition:p_equal_2}, and shows that the finite quotients are already realized by the rational group $\SO(q,\Q)$.
		\end{remark}

	\subsection{Cofiltration of the classical special orthogonal group}\label{section:classical}
		
		We consider here in detail the classical case of rational special orthogonal matrices, giving a presentation of $\SO_3(\Q)$ as a dense subgroup of a profinite group. We prove the statements and the conjectures of \cite{BokelavadzeCaserta2017}.

		\smallskip
		By \Cref{proposition:p_equal_2}, the coefficients of every matrix $X\in\SO_3(\Q)$ are rational numbers with odd denominators. Thus, all matrices of this group can be reduced modulo $2^{j}$, and we use the notation of \Cref{corollary:inverse_limit}:
		\begin{align*}
			G & = \SO_{3}(\Q_{2})  = \{X\in\M_{3}(\Z_{2}) \mid X^{t}X=I_{3},\ \det X=1\},\\
			G(j) =\{X\in & G \mid X\equiv I_{3} \!\! \mod{2^{j}}\}  \quad \text{ and } \quad \Xi_{j}=\pi_{j}(\SO_{3}(\Q))\cong G/G(j). 
		\end{align*} 
		In particular, we have the reduction map
		\begin{equation}
			\pi_1\colon \SO_3(\Q)\to \SO_3(\Z/2\Z)
		\end{equation}
		where a matrix $X=(x_{ij})$ is mapped in the matrix $\bar X=(x_{ij}\bmod 2)$.

		\medskip
		\begin{remark}\label{remark:SO3(Z/2Z)}
			The reduction $\pi_{1}$ is surjective and the image
			\begin{equation*}
				\SO_{3}(\F_{2}):=\{X \in \M_{3}(\F_{2}) : X^tX=XX^t = I_3\}
			\end{equation*}
			is isomorphic to the symmetric group on three elements $S_3$. In fact, it is the group of the six permutation matrices of size three. See also \cite[Section~VII]{SvampaManciniWinter}.
			
		\end{remark}

		\bigskip

		By the representation given in \cite{Cremona}, which has been generalized in \eqref{eq:int_par_SO}, we know that a matrix of the group $\SO_3(\Q)$ has the shape
		\begin{equation}\label{eq:int_par_SO3Q}
			\frac{1}{m^2+n^2+s^2+t^2}
			\begin{pmatrix}
				m^2+n^2-s^2-t^2 & 2mt+2ns & 2nt-2ms\\  2ns-2mt & m^2-n^2+s^2-t^2 & 2st+2mn\\  2nt+2ms & 2st-2mn & m^2-n^2-s^2+t^2
			\end{pmatrix}
		\end{equation}
		where $(0,0,0,0) \neq(m,n,s,t)\in\Z^4$. The matrix does not change if $(m,n,s,t)$ is multiplied by a nonzero integer, so we may assume that $(m,n,s,t)$ is \emph{primitive}, that is, $\gcd(m,n,s,t)=1$.
		
		\medskip

		\subsubsection{Kernel}
	
			We describe now the kernel of the reduction $\pi_{1}$ of $\SO_{3}(\Q)$ modulo 2. Let $K:=\ker(\pi_1)=\SO_{3}(\Q)\cap G(1)$. A matrix is in the kernel if and only if its reduction modulo 2 is the identity matrix. This means that the rational numbers on the main diagonal $x_{ii}$ have to be the ratio of two odd numbers (after reducing to the lowest terms). On the contrary, the coefficients outside the main diagonal $x_{ij}$, for $i \neq j$, must be the ratio of an even numerator and an odd denominator. The following proposition describes the matrices of the kernel $K$ in terms of the integer parametrization \eqref{eq:int_par_SO3Q}.
			
			\begin{proposition}\label{lemma:par_ker}
				Let $X\in\SO_{3}(\Q)$ be given by \eqref{eq:int_par_SO3Q} with $(m,n,s,t)$ primitive. Then $X\in K$ if and only if $m^2+n^2+s^2+t^2$ is odd, that is, if and only if exactly one or exactly three of the integers $m,n,s,t$ are odd.
			\end{proposition}
			\begin{proof}
				Let $\mathcal{D}=m^2+n^2+s^2+t^2$ and let $r\in\{1,2,3,4\}$ be the number of odd integers among $m,n,s,t$.
			
				If $r\in\{1,3\}$, then $\mathcal{D}$ is odd, the numerators outside the main diagonal are even, and the numerators on the main diagonal are odd, since they differ from $\mathcal{D}$ by twice a sum of squares. Hence $X\equiv I_{3}\pmod 2$.
			
				If $r=2$, then $\mathcal{D}\equiv 2\pmod 4$. Exactly one of the three integers $mt+ns$, $nt-ms$, $st+mn$ is odd, according to whether the two odd parameters are $\{m,t\}$ or $\{n,s\}$, $\{n,t\}$ or $\{m,s\}$, $\{s,t\}$ or $\{m,n\}$. The corresponding entry $x_{12}$, $x_{13}$ or $x_{23}$ is then the ratio of two integers which are $2\pmod 4$, so it is odd and $X\notin K$.
			
				If $r=4$, then $\mathcal{D}\equiv 4\pmod 8$, while $m^2+n^2-s^2-t^2\equiv 0\pmod 8$ because odd squares are $ 1\pmod 8$. Hence $x_{11}$ is even and $X\notin K$.
			\end{proof}
			
			\begin{remark}
				For parameters which are not necessarily primitive, \Cref{lemma:par_ker} reads: three integers are odd and one is even; or three integers are even and one is odd; or all of four integers are even and there is a unique integer of minimum $2$-adic valuation or there are exactly three integers of minimum $2$-adic valuation. In terms of quaternions, $K$ is the image of the Lipschitz quaternions $m + n \bi + s\bj + t\bk \in \Z^{4}$ of odd norm.
			\end{remark}

		\smallskip

		\subsubsection{Semidirect products}

			We have the following short exact sequence of groups
			\begin{equation}\label{eq:exact_sequence_SO3Q}
				\begin{tikzcd}
					1 \arrow[r] & K=\ker(\pi_1) \arrow[r] & \SO_3(\Q) \arrow[r,"\pi_1"] & \SO_3(\Z/2\Z)\cong S_{3} \arrow[r] &  1.
				\end{tikzcd}
			\end{equation}
			
			
			
			Let $C_{i}$ denote the cyclic group of order $i$.
			
			\begin{proposition}\label{proposition:splitting}
				The sequence \eqref{eq:exact_sequence_SO3Q} splits. Consequently, 
				\begin{equation*}
					\SO_{3}(\Q)=K\rtimes S_{3}
				\end{equation*}	
				and
				\begin{equation*}
					\Xi_{j}=K_{j}\rtimes S_{3}=T_{j}\rtimes C_{2}=(K_{j}\rtimes C_{3})\rtimes C_{2},
				\end{equation*}
				where $K_{j}\cong G(1)/G(j)$ is the kernel of $\Xi_{j}\to\Xi_{1}$ and $T_{j}$ is a normal subgroup of index $2$ in $\Xi_{j}$. Moreover, $K_{j}$ is the largest normal $2$-subgroup of $\Xi_{j}$, and it is the intersection of the three Sylow $2$-subgroups of $\Xi_{j}$, for every $j\geq 1$.
			\end{proposition}
			\begin{proof}
				Let $\Pi_{\sigma}$ denote the permutation matrix of $\sigma\in S_{3}$, the map $\sigma\mapsto \operatorname{sgn}(\sigma)\Pi_{\sigma}$ is a homomorphism $S_{3}\to\SO_{3}(\Z)$ which is a section of $\pi_{1}$. Indeed, we have $\det(\operatorname{sgn}(\sigma)\Pi_{\sigma})=\operatorname{sgn}(\sigma)^{3}\operatorname{sgn}(\sigma)=1$ and $\operatorname{sgn}(\sigma)\Pi_{\sigma}\equiv\Pi_{\sigma}\pmod 2$.
				
				The preimage $T_{j}$ of $A_{3}$ is normal of index $2$, and the section restricted to $A_{3}$, respectively to a transposition, gives $T_{j}=K_{j}\rtimes C_{3}$ and $\Xi_{j}=T_{j}\rtimes C_{2}$.

				
				The group $K_{j}$ is a $2$-group, since it is contained in the kernel $\{I+Y \colon Y \in \M_{3}(2\Z/2^{j}\Z)\}$ of the reduction $\mathrm{GL}_{3}(\Z/2^{j}\Z)\to\mathrm{GL}_{3}(\Z/2\Z)$, which has order $2^{9(j-1)}$, it is normal, and $\Xi_{j}/K_{j}\cong S_{3}$ has three Sylow $2$-subgroups with trivial intersection.
			\end{proof}

			For instance, the complements of $K_{j}$ in $T_{j}$ and of $T_{j}$ in $\Xi_{j}$ are generated, for every $j$, by the images of
			\begin{equation*}
				\begin{pmatrix}
					0 & 1 & 0 \\
					0 & 0 & 1 \\
					1 & 0 & 0
				\end{pmatrix} \qquad \text{and} \qquad
				\begin{pmatrix}
					-1 & 0 & 0 \\
					0 & 0 & -1 \\
					0 & -1 & 0
				\end{pmatrix}.
			\end{equation*}

		\medskip

		\subsubsection{The congruence filtration}

			Let $\sk$ be the $\Z_{2}$-module of the skew-symmetric matrices in $\M_{3}(\Z_{2})$. Let $E$ be the $3\times 3$ matrix with entries $0$ on the main diagonal and $1$ elsewhere. The following lemmas provide a description of the kernels of the $j$-th reduction for $j\geq 2$ and of the first reduction, respectively.
			
			\begin{lemma}\label{lemma:Cayley}
				For $j\geq 2$, the Cayley transform $\cay(S)=(I-S)(I+S)^{-1}$ is a bijection from $2^{j-1}\sk$ onto $G(j)$, and $\cay(S)\equiv I-2S\pmod{2^{2j-1}}$.
			\end{lemma}
			\begin{proof}
				If $S\in 2^{j-1}\sk$, then $X=(I-S)(I+S)^{-1}=I-2S(I+S)^{-1}$ belongs to $G(j)$. Finally, the previous relation is equivalent to $X-I+2S=(I-X)S$ that implies $X\equiv I-2S \pmod{2^{2j-1}}$. Conversely, let $X\in G(j)$, $X=I+2^{j}Y$ with $Y\in\M_{3}(\Z_{2})$. Then $I+X=2(I+2^{j-1}Y)$, and $I+X$ is invertible over $\Q_{2}$.
				Hence $ S = (I-X)(I+X)^{-1}$ is a skew-symmetric matrix in $2^{j-1}\M_{3}(\Z_{2})$, with $\cay(S)=X$.
			\end{proof}
			
			\begin{lemma}\label{lemma:level_one}
				If $X=I+2Y\in G(1)$, then $Y\equiv\diag(d_{1},d_{2},d_{3})+\alpha E\pmod 2$ with $d_{1}+d_{2}+d_{3}=0$. Furthermore, the map $X\mapsto(d_{1},d_{2},d_{3};\alpha)$ is a homomorphism of $G(1)$ onto
				\begin{equation*}
					V=\{(d_{1},d_{2},d_{3}; \alpha )\in\F_{2}^{3}\times\F_{2}\colon d_{1}+d_{2}+d_{3}=0\}\cong\F_{2}^{3},
				\end{equation*}
				with kernel $G(2)$.
			\end{lemma}
			\begin{proof}
				The map $X\mapsto Y\bmod 2$ is a homomorphism from $G(1)$ to the additive group $\M_{3}(\F_{2})$ with kernel $G(2)$. From $X^{t}X=I$ we get $Y+Y^{t}+2Y^{t}Y=0$. Hence $Y\bmod 2$ is symmetric and, comparing the diagonal entries, $y_{ii}+y_{ii}^{2}+\sum_{j\neq i}y_{ji}^{2}=0$, then $\sum_{j\neq i}y_{ji}\equiv 0\pmod 2$ for $i=1,2,3$. This forces $y_{12}\equiv y_{13}\equiv y_{23}\pmod 2$. Moreover, $1=\det X\equiv 1+2\operatorname{tr}Y\pmod 4$ gives $\operatorname{tr}Y\equiv 0\pmod 2$. So the image is contained in $V$. On the other hand, the matrices $k_{2},k_{3},k_{4}$ of \eqref{eq:generators_of_K} below belong to $G(1)$ and their images $(1,0,1;0),(0,1,1;1),(1,1,0;0)$ are linearly independent over $\F_{2}$.
			\end{proof}
			
			\begin{theorem}\label{theorem:orders}
				For every $j\geq 1$ we have $[G(j):G(j+1)]=8$. Consequently, for every $j\geq 1$,
				\begin{equation*}
					|\Xi_{j}|=3\cdot 2^{3j-2},\qquad |T_{j}|=3\cdot 2^{3j-3},\qquad |K_{j}|=2^{3j-3}.
				\end{equation*}
			\end{theorem}
			\begin{proof}
				Let us first compute the index. For $j=1$, $[G(1)\colon G(2)]$ is given in \Cref{lemma:level_one} and it is equal to $|\F_{2}^{3}|=8$. Let $j\geq 2$. By \Cref{lemma:Cayley}, since $2j-1\geq j+1$, two elements of $G(j)$ are congruent modulo $2^{j+1}$ if and only if the corresponding matrices $S\in 2^{j-1}\sk$ are congruent modulo $2^{j}$. Therefore $[G(j):G(j+1)]=|\sk/2\sk|=8$, since $\sk/2\sk$ is the space of all skew-symmetric matrices on $\F_{2}$. Finally, $|\Xi_{1}|=6$ by \Cref{remark:SO3(Z/2Z)} and $\Xi_{j}\cong G/G(j)$ by \Cref{corollary:inverse_limit}, so that $|\Xi_{j}|=6\cdot 8^{j-1}$. The other orders follow from \Cref{proposition:splitting}.
			\end{proof}
			
			\begin{corollary}\label{corollary:pro2}
				The closure $\Kt=G(1)=\varprojlim K_{j}$ of $K$ in $G=\SO_{3}(\Q_{2})$ is a pro-$2$ group, and $K$ is a countable dense subgroup of $\Kt$. In particular, $K$ is residually a finite $2$-group.
			\end{corollary}
			
			\smallskip
			
			Denoting
			\begin{equation*}
				\Gamma_{j}:=\{X\in \M_{3}(\Z/2^{j}\Z) \colon XX^t=I_{3},\ \det(X)=1 \},
			\end{equation*}
			we obtain the following table, where $P_{j}$ denotes a Sylow $2$-subgroup of $\Xi_{j}$ having order $2^{3j-2}$, and the values of $|\Gamma_{j}|$ are those computed in \cite{BokelavadzeCaserta2017}. Recall that $\pi_{j}\colon\SO_{3}(\Q)\to\Gamma_{j}$ is surjective only for $j=1$.
			\begin{center}
				\renewcommand{\arraystretch}{1.12}
				\begin{tabular}{c|c|c|c|c|c|c|c|c}
					$j$	&	$|\Gamma_{j}|$	&	$|\Xi_{j}|$	&	$|P_{j}|$ &	$|K_{j}|$	&	$|T_{j}|$	&	$[T_{j}\colon K_{j}]$	&	$[\Xi_{j}\colon T_{j}]$ & $[\Gamma_{j}\colon \Xi_{j}]$\\
					\hline
					$2$	&	$2^{6}\cdot 3$	&	$2^{4}\cdot 3$	&	$2^{4}$	&	$2^3$	&	$2^{3}\cdot 3$	&	$3$	&	$2$ & $4$\\
					$3$	&	$2^{9}\cdot 3$	&	$2^{7}\cdot 3$	&	$2^{7}$	&	$2^6$	&	$2^{6}\cdot 3$	&	$3$	&	$2$ & $4$\\
					$4$	&	$2^{12}\cdot 3$	&	$2^{10}\cdot 3$	&	$2^{10}$	&	$2^9$	&	$2^{9}\cdot 3$	&	$3$	&	$2$ & $4$\\
					$5$	&	$2^{15}\cdot 3$	&	$2^{13}\cdot 3$	&	$2^{13}$	&	$2^{12}$	&	$2^{12}\cdot 3$	&	$3$	&	$2$ & $4$\\
					$6$	&	$2^{18}\cdot 3$	&	$2^{16}\cdot 3$	&	$2^{16}$	&	$2^{15}$	&	$2^{15}\cdot 3$	&	$3$	&	$2$ & $4$\\
				\end{tabular}
			\end{center}

		\subsubsection{Squares and commutators}

			Commutators are $[x,y]=xyx^{-1}y^{-1}$ and let $[A,B]$ denote the closed subgroup generated by the commutators between elements of $A$ and $B$.
			
			For $\bv=(v_{1},v_{2},v_{3})\in\Z_{2}^{3}$, let
			\begin{equation*}
				S_{\bv}=\begin{pmatrix}
					0 & -v_{3} & v_{2} \\
					v_{3} & 0 & -v_{1} \\
					-v_{2} & v_{1} & 0
				\end{pmatrix}\in\sk
			\end{equation*}
			be the matrix of the vector product $\bw \mapsto \bv \times \bw$, for $\bw \in \Z_{2}^{3}$.
			

			\begin{definition}\label{definition:classes}
				For $x\in G(1)$ we put $\cl_{1}(x)=(\bd,\alpha)\in V$ as in \Cref{lemma:level_one}. For $j\geq 2$ and $x\in G(j)$, by \Cref{lemma:Cayley} we have $x\equiv I-2^{j}S_{\bv}\pmod{2^{j+1}}$ for some $\bv\in\Z_{2}^{3}$, and we put $\cl_{j}(x)=\bv\bmod 2\in\F_{2}^{3}$.
			\end{definition}
			
			Since $(I+2^{j}Y)(I+2^{j}Y')\equiv I+2^{j}(Y+Y')\pmod{2^{2j}}$, each $\cl_{j}$ is a homomorphism with kernel $G(j+1)$, and by \Cref{theorem:orders} it induces an isomorphism $G(j)/G(j+1)\cong\F_{2}^{3}$ for $j\geq 2$. On $\F_{2}^{3}$ we use the notation
			\begin{equation*}
				t(\bv)=v_{1}+v_{2}+v_{3},\quad \one=(1,1,1),\quad \boldsymbol{f}=(0,1,1),\quad \bd\circ \bv=(d_{1}v_{1},d_{2}v_{2},d_{3}v_{3}),
			\end{equation*}
			where $\bd = (d_{1},d_{2},d_{3})$, and $U_{0}=\ker t$.
			Let 
			\begin{equation*}
				\Pi=\begin{pmatrix}
					1 & 0 & 0 \\
					0 & 0 & 1 \\
					0 & 1 & 0
				\end{pmatrix}\in\SO_{3}(\Z),
			\end{equation*}
			be the permutation matrix of the transposition $(2\,3)$, that is $\Pi \bv=(v_{1},v_{3},v_{2})$.

			\begin{lemma}\label{lemma:matrix_identities}
				Let $ \bd \in\F_{2}^{3}$ with $t(\bd)=0$, $D=\diag(\bd)$, and $\bv,\bw\in\F_{2}^{3}$. Over $\F_{2}$ we have:
				\begin{enumerate}[label=\textup{(M\arabic*)},leftmargin=3.2em]
					\item $D^{2}=D$, $E^{2}=E$ and $DE+ED=S_{\bd}$;
					\item $[S_{\bv},D]=S_{\bd\circ \bv}$;
					\item $[S_{\bv},E]=S_{\bv+t(\bv)\one}$;
					\item $[S_{\bv},S_{\bw}]=S_{\bv\times \bw}$;
					\item $\Pi S_{\bv}\Pi=S_{\Pi \bv}$, $\Pi E\Pi=E$ and $\Pi D\Pi=\diag(\Pi \bd)$.
				\end{enumerate}
			\end{lemma}

			\smallskip
			
			Let $s=-\Pi$. It is an involution which does not belong to $G(1)$.
			
			\begin{lemma}\label{lemma:squares_and_commutators}
				\begin{enumerate}[label=\textup{(\roman*)},itemsep=0.15cm]
					\item If $x\in G(1)$ and $\cl_{1}(x)=(\bd,\alpha)$, then $x^{2}\in G(2)$ and $\cl_{2}(x^{2})=\alpha\bd$.
					
					\item If $j\geq 2$ and $x\in G(j)$, then $x^{2}\in G(j+1)$ and $\cl_{j+1}(x^{2})=\cl_{j}(x)$.
					
					\item If $x,z\in G(1)$ with $\cl_{1}(x)=(\bd,\alpha)$ and $\cl_{1}(z)=(\bd',\alpha')$, then $[x,z]\in G(2)$ and $\cl_{2}([x,z])=\alpha'\bd+\alpha\bd'$.
					
					\item If $j\geq 2$, $x\in G(j)$ with $\cl_{j}(x)=\bv$, and $z\in G(1)$ with $\cl_{1}(z)=(\bd,\alpha)$, then 
					\begin{equation*}
						[x,z]\in G(j+1) \quad \text{ and } \quad  \cl_{j+1}([x,z])=\bd\circ \bv + \alpha\,(\bv+t(\bv)\one).
					\end{equation*}
				
					\item If $i,j\geq 1$, $x\in G(i)$ and $z\in G(j)$, then $[x,z]\in G(i+j)$. If moreover $i,j\geq 2$, then $\cl_{i+j}([x,z])=\cl_{i}(x)\times\cl_{j}(z)$.
					
					\item $\cl_{1}(sxs^{-1})=(\Pi \bd,\alpha)$ for $x\in G(1)$, and $\cl_{j}(sxs^{-1})=\Pi\cl_{j}(x)$ for $x\in G(j)$, $j\geq 2$. In particular, $\cl_{j}([x,s])=(v_{2}+v_{3})\boldsymbol{f}$ for $x\in G(j)$, $j\geq 2$, with $\cl_{j}(x)=\bv$.
				\end{enumerate}
			\end{lemma}
			\begin{proof}
				If $x=I+2^{j}Y$, then $x^{2}=I+2^{j+1}(Y+2^{j-1}Y^{2})$. For $j\geq 2$ this gives (ii). For $j=1$, we have to compute $Y+Y^{2}$ modulo $2$: by (M1), $Y^{2}\equiv D +\alpha(DE+ED) +\alpha E = D+\alpha S_{\bd}+\alpha E$. Hence $Y+Y^{2}\equiv \alpha S_{\bd}$, which is (i).
			
				If $x=I+2^{i}Y$ and $z=I+2^{j}W$, then $xz-zx=2^{i+j}[Y,W]$ and
				\begin{equation*}
					[x,z]=I+(xz-zx)(zx)^{-1}\equiv I+2^{i+j}[Y,W]\pmod{2^{i+j+1}},
				\end{equation*}
				because $(zx)^{-1}\equiv I\pmod 2$. Now (iii) follows from $[D+\alpha E,D'+\alpha'E]=\alpha'(DE+ED)+\alpha(D'E+ED')=S_{\alpha'\bd+\alpha\bd'}$, (iv) from (M2) and (M3), and (v) from (M4).
				
				Finally, (vi) follows from $sYs^{-1}=\Pi Y\Pi$ and (M5), since $[x,s]=x\,(sxs^{-1})^{-1}$ and $\bv+\Pi \bv=(v_{2}+v_{3})\boldsymbol{f}$.
			\end{proof}
		
			\smallskip
			
			By (iv) with $\alpha=0$, $\bv=\be_{i}$ and $d_{i}=1$, the classes of the commutators $[x,z]$, with $x\in G(j)$ and $z\in G(1)$, span $\F_{2}^{3}$. Hence
			\begin{equation}\label{eq:span}
				G(j+1)\subseteq [G(j),G(1)]\,G(j+2) \qquad \text{for every } j\geq 2.
			\end{equation}
		
			\begin{lemma}[Lifting]\label{lemma:lifting}
				Let $H$ be a closed subgroup of $G$ and let $m\geq 2$. If $G(m)\subseteq H\,G(m+1)$, then $G(m)\subseteq H$.
			\end{lemma}
			\begin{proof}
				By hypothesis, every class in $G(m)/G(m+1)$ contains an element $h\in H\cap G(m)$. By \Cref{lemma:squares_and_commutators}\,(ii), $h^{2^{j-m}}\in H\cap G(j)$ and $\cl_{j}(h^{2^{j-m}})=\cl_{m}(h)$ for every $j\geq m$. Thus, the canonical projection maps $H\cap G(j)$ onto $G(j)/G(j+1)$, for every $j\geq m$.
				
				Let $n>m$ and set $Q_{j}=G(j)/G(n)$ for $m\leq j\leq n$. Let $M$ be the image of $H\cap G(m)$ in $Q_{m}$. For $m\leq j<n$, the subgroup $M\cap Q_{j}$ contains the image of $H\cap G(j)$, hence it maps onto $Q_{j}/Q_{j+1}\cong G(j)/G(j+1)$. Therefore
				\begin{equation*}
					|M|=\prod_{j=m}^{n-1}\bigl|(M\cap Q_{j})\,Q_{j+1}/Q_{j+1}\bigr|=8^{\,n-m}=|Q_{m}|.
				\end{equation*}
				We get $M=Q_{m}$, that is, $G(m)\subseteq H\,G(n)$ for every $n$. Since $H$ is closed, $G(m)\subseteq\bigcap_{n}H\,G(n)=H$.
			\end{proof}
			
			\medskip
			
		\subsubsection{Nilpotency class of the kernels.}
			
			Let $G(2)^{0}:=\cl_{2}^{-1}(U_{0})$, a closed normal subgroup of $G$ with $G(2) \supset G(2)^{0} \supset G(3)$, of index $2$ in $G(2)$.
		
			\begin{theorem}\label{theorem:kernel}
				\begin{enumerate}[label=\textup{(\alph*)}]
					\item We have
					\begin{gather*}
						[G(1),G(1)]=G(2)^{0},\qquad [G(2)^{0},G(1)]=G(3),\\
						[G(j),G(1)]=G(j+1)\quad \text{for every } j\geq 2.
					\end{gather*}
					Hence the lower central series of $\Kt=G(1)$ is $\gamma_{2}(G(1))=G(2)^{0}$ and $\gamma_{j}(G(1))=G(j)$ for $j\geq 3$.
					
					\item The Frattini subgroup of $G(1)$ is $G(2)^{0}$, and $G(1)/G(2)^{0}\cong(\Z/2\Z)^{4}$.
					
					\item For every $j\geq 2$, the group $K_{j}=G(1)/G(j)$ is nilpotent of class exactly $j-1$ and has exponent $2^{j-1}$. For $j\geq 3$ it cannot be generated by fewer than four elements.
				\end{enumerate}
			\end{theorem}
			\begin{proof}
				\begin{enumerate}[label=\textup{(\alph*)}]
					\item
					
					For $j\geq 2$, the inclusion $[G(j),G(1)]\subseteq G(j+1)$ is \Cref{lemma:squares_and_commutators}\,(v). The other one follows from \eqref{eq:span} and \Cref{lemma:lifting} with $m=j+1$ and $H=[G(j),G(1)]$.
					
					At the first level, by \Cref{lemma:squares_and_commutators}\,(iii), the commutators of $G(1)$ lie in $G(2)$ with classes $\alpha'\bd+\alpha \bd'\in U_{0}$, so that $[G(1),G(1)]\subseteq G(2)^{0}$. Every element of $U_{0}$ occurs (take $\alpha=0$, $\alpha'=1$) and moreover, $[G(1),G(1)]\supseteq[G(2),G(1)]=G(3)$. Hence $[G(1),G(1)]=G(2)^{0}$.
					
					Finally, at the second level, $[G(2)^{0},G(1)]\subseteq G(3)$ again  by \Cref{lemma:squares_and_commutators}\,(v). On the other hand, by \Cref{lemma:squares_and_commutators}\,(iv) with $\alpha=0$, the classes $\cl_{3}([x,z])$, for $x\in G(2)^{0}$, include $\be_{1}$, $\be_{2}$, and $\be_{3}$ (respectively, for $\bv=(1,1,0)$ and $\bd=(1,0,1)$,  $\bv=(1,1,0)$ and $\bd=(0,1,1)$,  $\bv=(1,0,1)$ and $\bd=(0,1,1)$). By \Cref{lemma:lifting}, $[G(2)^{0},G(1)]=G(3)$.
					
					\item  By \cite[Proposition 1.13]{DixonDuSautoyMannSegal1999}, the Frattini subgroup of the pro-2 group $G(1)$ is given by the closure of $G(1)^{2}[G(1),G(1)]$, where $G(1)^{2}$ denotes the subgroup generated by the squares of the elements of $G(1)$. \Cref{lemma:squares_and_commutators}\,(i) asserts that the square of every element of $G(1)$ lies in $G(2)$ with class $\alpha\,\bd\in U_{0}$. Thus, the Frattini subgroup is exactly $G(2)^{0}$.
					Moreover, $G(1)/G(2)^{0}$ is an elementary abelian group of order $8\cdot 2=16$.
					
					\item By (a), $\gamma_{j}(G(1))\subseteq G(j)$, while $\gamma_{j-1}(G(1))\not\subseteq G(j)$, and therefore the nilpotency class of $K_{j}=G(1)/G(j)$ is $j-1$. If $x\in G(1)$, then $x^{2}\in G(2)$ and $x^{2^{j-1}}\in G(j)$ by \Cref{lemma:squares_and_commutators}\,(ii). On the other hand, for the matrix $k_{3}$ of \eqref{eq:generators_of_K} we have $\cl_{1}(k_{3})=(0,1,1;1)$, from which it follows that $\cl_{2}(k_{3}^{2})=\boldsymbol{f}\neq 0$ by \Cref{lemma:squares_and_commutators}\,(i), and $k_{3}^{2^{j}}\in G(j+1)\setminus G(j+2)$ for every $j\geq 1$ by \Cref{lemma:squares_and_commutators}\,(ii). The image of $k_{3}$ in $K_{j}$ has order $2^{j-1}$. The last assertion follows from (b), because $G(2)^{0}\supset G(3)$.
				\end{enumerate} 
			\end{proof}
		
		\smallskip
		
		\subsubsection{Generators}

			In \cite{BokelavadzeCaserta2017}, the authors had listed four generators for the groups $\Xi_{j}$, $j=1,2,\dots$,
			\begin{equation}\label{eq:generators_Xi_j}
				\begin{gathered}
					A_x=\begin{pmatrix}
						1&0&0\\
						0&0&-1\\
						0&1&0
					\end{pmatrix},\quad
					B_x=\begin{pmatrix}
						1&0&0\\
						0&\frac{3}{5}&\frac{4}{5}\\
						0&-\frac{4}{5}&\frac{3}{5}
					\end{pmatrix}, \\
					B_y=\begin{pmatrix}
						0&0&-1\\
						-1&0&0\\
						0&1&0
					\end{pmatrix},\quad
					C=\begin{pmatrix}
						\frac{1}{3}&-\frac{2}{3}&\frac{2}{3}\\
						\frac{2}{3}&-\frac{1}{3}&-\frac{2}{3}\\
						\frac{2}{3}&\frac{2}{3}&\frac{1}{3}
					\end{pmatrix},
				\end{gathered}
			\end{equation}
			and the following ones as generators of a Sylow $2$-subgroup:
			\begin{equation*}
				A_x,\qquad B_x,\qquad
				B_z=\begin{pmatrix}
					\frac{3}{5}&-\frac{4}{5}&0\\
					\frac{4}{5}&\frac{3}{5}&0\\
					0&0&1
				\end{pmatrix},\qquad C.
			\end{equation*}
			For the kernel we consider the matrices
			\begin{equation}\label{eq:generators_of_K}
				\begin{gathered}
				k_1=\left(\begin{matrix}
					\frac{3}{5} & \frac{4}{5} & 0 \\
					-\frac{4}{5} & \frac{3}{5} & 0 \\
					0 & 0 & 1
				\end{matrix}\right), \quad
				k_2=\left(\begin{matrix}
					\frac{3}{5} & 0 & -\frac{4}{5} \\
					0 & 1 & 0 \\
					\frac{4}{5} & 0 &\frac{3}{5}
				\end{matrix}\right), \\
				k_3=\left(\begin{matrix}
					-\frac{1}{3} & -\frac{2}{3} & -\frac{2}{3} \\
					\frac{2}{3} & \frac{1}{3} & -\frac{2}{3} \\
					\frac{2}{3} & -\frac{2}{3} & \frac{1}{3}
				\end{matrix}\right), \quad
				k_4=\left(\begin{matrix}
					-1 & 0 & 0 \\
					0 & -1 & 0 \\
					0 & 0 & 1
				\end{matrix}\right).
				\end{gathered}
			\end{equation}
			Note that for $K_{2}=G(1)/G(2)\cong \F_{2}^{3}$ we only need three generators. The fact that a finite verification suffices to prove that these matrices generate $\Xi_{j}$, $P_{j}$ and $K_{j}$ for \emph{every} $j$ is a consequence of the following Frattini-type argument.
			
			\begin{proposition}\label{proposition:Frattini_argument}
				Let $H$ be a closed subgroup of $G(1)=\Kt$ such that $H\,G(3)=G(1)$. Then $H=G(1)$.
			\end{proposition}
			\begin{proof}
				We have $G(2)\subseteq G(1)=H\,G(3)$, so $G(2)\subseteq H$ by \Cref{lemma:lifting} with $m=2$. Therefore $G(1)=H\,G(3)\subseteq H\,G(2)=H$.
			\end{proof}

			\begin{corollary}\label{corollary:generators}
				\begin{enumerate}[label=\textup{(\alph*)}]
					\item A subset of $\Kt$ generates a dense subgroup of $\Kt$ if and only if its image under the projection modulo the Frattini subgroup spans $G(1)/G(2)^{0}$. In this case, the same subset generates $K_{j}$, for every $j \geq 1$.
					
					\item A subset of $G=\SO_{3}(\Q_{2})$ whose reduction modulo $8$ generates $\Xi_{3}$ (respectively, a Sylow $2$-subgroup $P_{3}$ of $\Xi_{3}$) generates $\Xi_{j}$ (respectively, a Sylow $2$-subgroup $P_{j}$ of $\Xi_{j}$), for every $j \geq 1$.
					
					\item The matrices $k_{1},k_{2},k_{3},k_{4}$ generate $K_{j}$, the matrices $A_{x},B_{x},B_{y},C$ generate $\Xi_{j}$, and the matrices $A_{x},B_{x},B_{z},C$ generate a Sylow $2$-subgroup of $\Xi_{j}$, for every $j\geq 1$.
				\end{enumerate}
			\end{corollary}
			\begin{proof}
				\begin{enumerate}[label=\textup{(\alph*)}]
					
					\item Let $H$ be the closure of the subgroup generated by the subset. If the image spans $G(1)/G(2)^{0}$, then the image of $H$ in the finite $2$-group $G(1)/G(3)$ generates it modulo its Frattini subgroup $G(2)^{0}/G(3)$ (\Cref{theorem:kernel}), hence $H\,G(3)=G(1)$ and $H=G(1)$ by \Cref{proposition:Frattini_argument}. The converse is clear.
					
					\item Let $H$ be the closure of the subgroup generated by the subset. By the hypothesis on $\Xi_{3}$, we have $H\,G(3) = G$. If $g\in G(1)$ and $g=hy$ with $h\in H$, $y\in G(3)$, then $h\in H\cap G(1)$. Hence $(H\cap G(1))G(3)=G(1)$, which implies $H\supseteq G(1)\supseteq G(3)$ by \Cref{proposition:Frattini_argument}. We conclude that $H = G$. \\
					Similarly, one can prove the statement for a Sylow 2-subgroup $P_{j}$ of $\Xi_{j}$ replacing $G$ with the preimage of a subgroup of order 2 of $\Xi_{1}\cong S_{3}$. 
					
					\item We have $\cl_{1}(k_{1})=\cl_{1}(k_{4})=(1,1,0;0)$, $\cl_{1}(k_{2})=(1,0,1;0)$, and $\cl_{1}(k_{3})=(0,1,1;1)$, which form a basis of $V$. Moreover, $k_{1}k_{4}\equiv I+4S_{\be_{3}}\pmod 8$, therefore $k_{1}k_{4}\in G(2)\setminus G(2)^{0}$. Hence the images of $k_{1},k_{2},k_{3},k_{4}$ form a basis of $G(1)/G(2)^{0}\cong \F_{2}^{4}$, and (a) applies. For the other two sets of matrices, a direct computation shows that they generate modulo $8$ groups of orders $384=|\Xi_{3}|$ and $128=|P_{3}|$ respectively, and (b) applies.
				\end{enumerate}
			\end{proof}
			
			The last assertion concerning $\Xi_{j}$ and $P_{j}$ could be proved adapting the proof for $K_{j}$, however direct computations show this immediately.

		\medskip

		\subsubsection{The Sylow $2$-subgroups}\label{section:Sylow}

			The group
			\begin{equation*}
				\Pt := G(1) \cup s\,G(1)=G(1)\rtimes\langle s\rangle
			\end{equation*}
			is a Sylow pro-$2$ subgroup of $G=\SO_{3}(\Q_{2})$, and $P_{j}:=\Pt/G(j)$ is a Sylow $2$-subgroup of $\Xi_{j}$, of order $2^{3j-2}$, generated by the images of $A_{x},B_{x},B_{z},C$. Let $\gamma_{1}(\Pt)=\Pt$ and $\gamma_{j+1}(\Pt)=[\gamma_{j}(\Pt),\Pt]$ be the lower central series. In this subsection, we prove the following theorem, conjectured in \cite{BokelavadzeCaserta2017}.

			\begin{theorem}\label{theorem:Sylow}
				For every $j\geq 3$, the Sylow $2$-subgroup $P_{j}$ of $\Xi_{j}$ has nilpotency class $2j-3$, exponent $2^{j-1}$. Its derived subgroup coincides with its Frattini subgroup and has order $2^{3j-6}$. In particular, $P_{j}/P_{j}'\cong(\Z/2\Z)^{4}$ and $P_{j}$ cannot be generated by fewer than four elements.
			\end{theorem}
			
			The theorem collects the results from \Cref{theorem:derived}, \Cref{corollary:class},  and \Cref{theorem:exponent} below. The only place where the congruences modulo $2$ of \Cref{lemma:squares_and_commutators} are not sufficient is the following lemma. 
			
			\begin{lemma}\label{lemma:fine_commutator}
				Let $j\geq 2$ and let $x\in G(j)$ with $\cl_{j}(x)\in\{0,\boldsymbol{f}\}$. Then $[x,s]\in G(j+1)$ and $\cl_{j+1}([x,s])\in\{0,\boldsymbol{f}\}$.
			\end{lemma}
			\begin{proof}
				Write $x=I+2^{j}Y$. By \Cref{lemma:Cayley}, $x=\cay(S)$ with $S=2^{j-1}T$, $T=S_{\bw}$ and $\bw\in\Z_{2}^{3}$, and $\cl_{j}(x)=\bw\bmod 2$. The hypothesis means that $w_{1}$ is even and $w_{2}\equiv w_{3}\pmod 2$.
				
				First we compute $Y$ modulo $4$. From $x(I+S)=I-S$ we get $x-I=-2S-(x-I)S$, that is, $Y=-T-2^{j-1}YT$. Substituting this expression for $Y$ in its right-hand side gives
				\begin{equation*}
					Y=-T+2^{j-1}T^{2}+2^{2j-2}YT^{2}\equiv -T+2^{j-1}T^{2}\pmod 4,
				\end{equation*}
				since $2j-2\geq 2$.
				
				Since $x$ is orthogonal, $x^{-1}=x^{t}=I+2^{j}Y^{t}$, and $T^{t}=-T$, $(T^{2})^{t}=T^{2}$ give $Y^{t}\equiv T+2^{j-1}T^{2}\pmod 4$. Now
				\begin{equation*}
					[x,s]=x\,(sx^{-1}s^{-1})=(I+2^{j}Y)(I+2^{j}sY^{t}s^{-1})\equiv I+2^{j}\bigl(Y+sY^{t}s^{-1}\bigr)\pmod{2^{j+2}},
				\end{equation*}
				because $2j\geq j+2$, and $\cl_{j+1}([x,s])$ is given by $Y+sY^{t}s^{-1} \pmod 4$. Since $s$ is orthogonal of determinant $1$, we have $sS_{\bw}s^{-1}=S_{s\bw}$ with $s\bw=-\Pi \bw$, hence
				\begin{equation*}
					Y+sY^{t}s^{-1}\equiv -S_{\bw}-S_{\Pi \bw}+2^{j-1}\bigl(S_{\bw}^{2}+S_{\Pi \bw}^{2}\bigr)\pmod 4.
				\end{equation*}
				The linear part is $-S_{\bw+\Pi \bw}$ with $\bw+\Pi \bw=(2w_{1},w_{2}+w_{3},w_{2}+w_{3})=2(w_{1},u,u)$, where $u=(w_{2}+w_{3})/2$. The quadratic part vanishes modulo $4$: this is clear if $j\geq 3$, while for $j=2$ we have $S_{\bw}^{2}+S_{\Pi \bw}^{2}=\bw\bw^{t}+(\Pi \bw)(\Pi \bw)^{t}-2|\bw|^{2}I\equiv 0\pmod 2$, because $\Pi \bw\equiv \bw\pmod 2$. Therefore
				\begin{equation*}
					[x,s]\equiv I-2^{j+1}S_{(w_{1},u,u)}\pmod{2^{j+2}},
				\end{equation*}
				and $[x,s]\in G(j+1)$ with $\cl_{j+1}([x,s])=(w_{1},u,u)\bmod 2=(0,u,u)=u\,\boldsymbol{f}\in\{0,\boldsymbol{f}\}$.
			\end{proof}
		
			\medskip
			
			For $j\geq 2$ we consider the subgroups
			\begin{equation*}
				M(j)=\cl_{j}^{-1}(\langle \be_{2},\be_{3}\rangle),\qquad N(j)=\cl_{j}^{-1}(\langle \boldsymbol{f}\rangle).
			\end{equation*}
			Together with $G(2)^{0}=\cl_{2}^{-1}(U_{0})$, they are closed and normal in $\Pt$: indeed, the subspaces $\langle \be_{2},\be_{3}\rangle$, $\langle \boldsymbol{f} \rangle$ and $U_{0}$ are $\Pi$-invariant and $G(1)$ acts trivially on $G(j)/G(j+1)$. Moreover,
			\begin{equation*}
				G(j)\supset M(j)\supset N(j)\supset G(j+1),
			\end{equation*}
			each of index $2$ in the previous one.

			\begin{proposition}\label{proposition:steps}
				\begin{enumerate}[label=\textup{(\alph*)}]
					\item $[G(j),\Pt]=[M(j),\Pt]=N(j)$ for every $j\geq 2$;
					
					\item $[N(j),\Pt]=M(j+1)$ for every $j\geq 2$;
					
					\item $[G(2)^{0},\Pt]=N(2)$.
				\end{enumerate}
			\end{proposition}
			\begin{proof}
				Since $[x,sz]=[x,s]\cdot s[x,z]s^{-1}$, for a closed normal subgroup $N$ of $\Pt$ the group $[N,\Pt]$ is the closed normal subgroup generated by the elements $[x,s]$ and $[x,z]$ with $x\in N$, $z\in G(1)$.
				
				\begin{enumerate}[label=\textup{(\alph*)}]
					\item Let $H$ be $[G(j),\Pt]$ or $[M(j),\Pt]$. For $x\in G(j)$ and $z\in G(1)$ we have $[x,z]\in G(j+1)$ and $\cl_{j}([x,s])\in\langle f\rangle$ by \Cref{lemma:squares_and_commutators}\,(vi), and we get $H\subseteq N(j)$. Conversely, if $\cl_{j}(x)=\be_{2}$ then $\cl_{j}([x,s])=\boldsymbol{f}$. Moreover, by \Cref{lemma:squares_and_commutators}\,(iv), for $x\in M(j)$ the classes $\cl_{j+1}([x,z])$ include $\be_{2}$, $\be_{3}$ and $\be_{1}+\be_{3}$. Therefore $G(j+1)\subseteq H\,G(j+2)$, that implies $G(j+1)\subseteq H$ by \Cref{lemma:lifting}. Thus $G(j+1)\subseteq H \subseteq N(j)$ with $[x,s]\notin G(j+1)$, and we have $H = N(j)$.
				
					\item Let $H=[N(j),\Pt]$. By \Cref{lemma:squares_and_commutators}\,(iv), if $x\in N(j)$, that is $\cl_{j}(x)\in\{0,f\}$, and $z\in G(1)$, then the class $\cl_{j+1}([x,z])$ is $0$ or $\bd \circ \boldsymbol{f} + \alpha\boldsymbol{f} \in\langle \be_{2},\be_{3}\rangle$. On the other hand, $[x,s]\in N(j+1)\subseteq M(j+1)$ by \Cref{lemma:fine_commutator}. Thus $H \subseteq M(j+1)$. Conversely, by (a), $M(j+1) \supseteq H\supseteq[G(j+1),\Pt]=N(j+1)$ and $[x,z]\in H \setminus N(j+1)$ if $\cl_{j}(x)=\boldsymbol{f}$ and $\cl_{1}(z)=(1,1,0;0)$. Hence $H = M(j+1)$.
				
					\item By (a) and \Cref{theorem:kernel},
					$N(2) = [G(2),\Pt] \supseteq [G(2)^{0},\Pt] \supseteq [G(2)^{0},G(1)] = G(3)$,
					while the element $[x,s]\in [G(2)^{0},\Pt]$ with $\cl_{2}(x)=(1,1,0)$ has class $\boldsymbol{f}$, so is not in $G(3)$. Thus $N(2) = [G(2)^{0},\Pt]$.
				\end{enumerate}
			\end{proof}
		
			\begin{theorem}\label{theorem:lower_central_series}
				The lower central series of $\Pt$ is given by
				\begin{equation*}
					\gamma_{3}(\Pt)=N(2),\qquad \gamma_{2j-2}(\Pt)=M(j),\qquad \gamma_{2j-1}(\Pt)=N(j)\qquad (j\geq 3).
				\end{equation*}
				In particular, $[\gamma_{2j-1}:\gamma_{2j}]=4$ and $[\gamma_{2j}:\gamma_{2j+1}]=2$ for every $j\geq 2$, and $[\Pt:\gamma_{3}(\Pt)]=2^{6}$.
			\end{theorem}
			\begin{proof}
				Since $\Pt$ is generated by $G(1)$ and $s$, the derived subgroup $\gamma_{2}(\Pt)$ is the closed normal subgroup generated by $[G(1),G(1)]=G(2)^{0}$ and by the elements
				\begin{equation*}
					z_{g}:=[g,s]=g\,(sg^{-1}s^{-1}),\qquad g\in G(1).
				\end{equation*}
				Consequently, $\gamma_{3}(\Pt)$ is the closed normal subgroup generated by $[G(2)^{0},\Pt]=N(2)$ and by the commutators $[z_{g},y]$, $y\in\Pt$. We show that the latter also belong to $N(2)$. By \Cref{lemma:squares_and_commutators}\,(vi), $\cl_{1}(z_{g})=( \bd+\Pi \bd;0)=(0,\delta,\delta;0)$ with $\delta=d_{2}+d_{3}$. Since $s^{2}=I$, we have $sz_{g}s^{-1}=z_{g}^{-1}$, hence $[z_{g},s]=z_{g}^{2}$, and $\cl_{2}(z_{g}^{2})=0$ by \Cref{lemma:squares_and_commutators}\,(i), because the last component of $\cl_{1}(z_{g})$ vanishes; thus $[z_{g},s]\in G(3)\subseteq N(2)$. For $z\in G(1)$ with $\cl_{1}(z)=(\bd',\alpha')$, \Cref{lemma:squares_and_commutators}\,(iii) gives $\cl_{2}([z_{g},z])=\alpha'(0,\delta,\delta)\in\langle \boldsymbol{f} \rangle$, that is, $[z_{g},z]\in N(2)$. Finally, $[z_{g},sz]=[z_{g},s]\cdot s[z_{g},z]s^{-1}\in N(2)$. This proves that $\gamma_{3}(\Pt)=N(2)$.
			
				By \Cref{proposition:steps}, $\gamma_{4}=[N(2),\Pt]=M(3)$, $\gamma_{5}=[M(3),\Pt]=N(3)$, and by induction $\gamma_{2j-2}=M(j)$, $\gamma_{2j-1}=N(j)$, for every $j\geq 3$. The indices follow from $N(j)\supset G(j+1)\supset M(j+1)\supset N(j+1)$, each of index $2$ in the previous one.
			\end{proof}

			\begin{theorem}\label{theorem:derived}
				The derived subgroup $\Pt'$ contains $G(2)^{0}$ with index $2$. In particular, $\Pt'\supset G(3)$ and $[\Pt:\Pt']=16$. Moreover, the Frattini subgroup of $\Pt$ coincides with $\Pt'$. Consequently, for every $j\geq 3$,
				\begin{equation*}
					\Phi(P_{j})=P_{j}',\qquad |P_{j}'|=2^{3j-6},\qquad P_{j}/P_{j}'\cong(\Z/2\Z)^{4},
				\end{equation*}
				and $P_{j}$ cannot be generated by fewer than four elements.
			\end{theorem}
			\begin{proof}
				By \Cref{theorem:kernel}, $Q:=G(1)/G(2)^{0}\cong \F_{2}^{4}$ is an elementary abelian group of order $16$, on which $s$ induces by conjugation a linear involution $\sigma$. In additive notation, the image of $z_{g}=[g,s]$ in $Q\cong \F_{2}^{4}$ is $(1+\sigma)g$. Since $G(1)$ acts trivially on $Q$ and $\sigma(1+\sigma)=1+\sigma$, the description of $\Pt'$ given in the proof of \Cref{theorem:lower_central_series} yields $\Pt'/G(2)^{0}=(1+\sigma)Q.$
				
				On $Q/Q_{2}\cong V$, where $Q_{2}=G(2)/G(2)^{0}$, the map $1+\sigma$ acts on the first classes as $(\bd,\alpha)\mapsto(0,d_{2}+d_{3},d_{2}+d_{3};0)$, with kernel $\{(0,\delta,\delta;\alpha) \mid \delta,\alpha\in\F_{2}\} \subset V$ of order $4$. Let $Q'\subseteq Q$ be the preimage of this kernel, a subgroup of order $8$; then $(1+\sigma)Q'\subseteq Q_{2}$ and it suffices to prove that $(1+\sigma)Q'=0$. Indeed, in this case $\ker(1+\sigma)=Q'$ and we have $|(1+\sigma)Q|=|Q/Q'|=2$. The group $Q'$ is generated by $Q_{2}$ and by the images of $g_{1}=\tfrac{1}{3}(2E-I)$, $g_{2}=\diag(1,-1,-1),$	whose classes are $\cl_{1}(g_{1})=(0,0,0;1)$ and $\cl_{1}(g_{2})=(0,1,1;0)$. Now $(1+\sigma)Q_{2}=0$, because $\cl_{2}([x,s])\in\langle \boldsymbol{f} \rangle\subseteq U_{0}$ for $x\in G(2)$. On the other hand, $(1+\sigma)g_{i}=0$ because $g_{1}$ and $g_{2}$ commute with $s$. This proves the first assertion and $[\Pt:\Pt']=[\Pt:G(2)^{0}]/2=16$.
			
				For the Frattini subgroup, it suffices to show that every square lies in $\Pt'$. For $x\in G(1)$ we have $x^{2}\in G(2)^{0}$. For $x=sg$ with $g\in G(1)$ we have $x^{2}=(sgs^{-1})g=(sgs^{-1}g^{-1})\,g^{2}=z_{g}^{-1}g^{2}\in\Pt'$. The statements on $P_{j}$ follow because $\Pt'\supseteq G(3)\supseteq G(j)$.
			\end{proof}
		
			\begin{corollary}\label{corollary:class}
				For every $j\geq 3$, the group $P_{j}$ is nilpotent of class exactly $2j-3$. The orders of its lower central factors are
				\begin{equation*}
					16,\ 4,\ \underbrace{4,\ 2,\ \dots,\ 4,\ 2}_{j-3 \text{ pairs}},\ 2.
				\end{equation*}
			\end{corollary}
			\begin{proof}
				We have $\gamma_{2j-2}(\Pt)=M(j)\subseteq G(j)$, while $\gamma_{2j-3}(\Pt)=N(j-1)$ contains $G(j)$ with index $2$. The first factor is computed in \Cref{theorem:derived}, the others follow from \Cref{theorem:lower_central_series}, and the last one is $N(j-1)/G(j)$, of order $2$.
			\end{proof}
			
			\begin{theorem}\label{theorem:exponent}
				For every $j\geq 3$, the exponent of $P_{j}$ is $2^{j-1}$.
			\end{theorem}
			\begin{proof}
				Let $x\in\Pt$. If $x\in G(1)$, then $x^{2}\in G(2)$ and $x^{4}\in G(3)$ by \Cref{lemma:squares_and_commutators}\,(i)--(ii). If $x=sg$ with $g\in G(1)$, then $x^{2}=(sgs^{-1})g\in G(1)$ and $\cl_{1}(x^{2})=(\bd+\Pi \bd;\,\alpha+\alpha)=(0,\delta,\delta;0)$. Hence $\cl_{2}(x^{4})=0$ by \Cref{lemma:squares_and_commutators}\,(i), that is, $x^{4}\in G(3)$. In both cases, \Cref{lemma:squares_and_commutators}\,(ii) gives $x^{2^{j-1}}=(x^{4})^{2^{j-3}}\in G(j)$. On the other hand, $K_{j}\subset P_{j}=\Pt/G(j)$ has exponent $2^{j-1}$ by \Cref{theorem:kernel}.
			\end{proof}
		
			The lower central series of $\Pt$ is summarized in the following table, where $z=[g,s]$ for any $g\in G(1)$ with $d_{2}\neq d_{3}$:
			\begin{center}
				\renewcommand{\arraystretch}{1.4}
				\begin{tabular}{c|c|c|c|c|c|c}
					$j$ & $2$ & $3$ & $4$ & $5$ & $6$ & $7$\\
					\hline
					$\gamma_{j}(\Pt)$ & $\langle z\rangle G(2)^{0}$ & $N(2)$ & $M(3)$ & $N(3)$ & $M(4)$ & $N(4)$\\
					$\log_{2}[\Pt:\gamma_{j}(\Pt)]$ & $4$ & $6$ & $8$ & $9$ & $11$ & $12$\\
				\end{tabular}
			\end{center}
			
			All the proofs of this section are independent of computer calculations. As a check, we have verified by computer, in the group $P_{6}=\Pt/G(6)$ of order $2^{16}$ realized by matrices modulo $64$: the formulas of \Cref{lemma:squares_and_commutators} and \Cref{lemma:fine_commutator}; that the terms $\gamma_{3},\dots,\gamma_{10}$ of the lower central series of $P_{6}$ coincide, as sets, with the images of
			\begin{equation*}
				N(2),\ M(3),\ N(3),\ M(4),\ N(4),\ M(5),\ N(5),\ M(6);
			\end{equation*}
			and that the lower central series of $K_{6}$ is the image of the chain $G(2)^{0}\supset G(3)\supset G(4)\supset G(5)\supset G(6)$.

			\begin{remark}
				The structure found here is consistent with the identification $\SO_{3}(\Q_{2})\cong D^{\times}/\Q_{2}^{\times}$, where $D$ is the quaternion division algebra over $\Q_{2}$: the chain $G(j)\supset M(j)\supset N(j)\supset G(j+1)$ plays the role of the filtration induced by the powers of the maximal ideal of the valuation ring of $D$, and the lower central factors of $\Pt$ have orders $4$ and $2$ alternately.
			\end{remark}

	\subsection{Cofiltration of other forms}\label{section:Cofiltration of other forms}
		
		First, we compute the orders of the finite quotients obtained by reductions for odd primes. Secondly, we furnish some examples that make clear what we have proved in the previous sections. In particular, in \Cref{example:4-3-12} we consider the reduction when the form is not the classic one, \Cref{example:13-30-390} presents a form whose algebra ramifies at more primes, and \Cref{example:4-27-108} shows that the reduction sometimes can be defined only after a change of basis.
		
		\begin{proposition}\label{proposition:index_odd_p}
			Let $p$ be an odd prime and let $q$ be as in \Cref{theorem:integral}, with matrix $A$. With the notation of \Cref{corollary:inverse_limit}, we have $[G(j):G(j+1)]=p^{3}$ for every $j\geq 1$. Hence $|\Xi_{j}|=p^{3(j-1)}|\Xi_{1}|$, the group $G(1)$ is a pro-$p$ group, and $[G(i),G(j)]\subseteq G(i+j)$ for all $i,j\geq 1$.
		\end{proposition}
		\begin{proof}
			Let $\sk=\so(A)=\{S\in\M_{3}(\Z_{p})\colon S^{t}A+AS=0\}$, a free $\Z_{p}$-module of rank $3$. For $X\in G(j)$, the matrix $I+X$ is invertible over $\Z_{p}$, since $I+X\equiv 2I\pmod p$, thus the Cayley transform $S=(I-X)(I+X)^{-1}$ belongs to $p^{j}\sk$. Conversely, $X=(I-S)(I+S)^{-1}\in G(j)$ for every $S\in p^{j}\sk$.
			
			Since $X\equiv I-2S\pmod{p^{2j}}$, two elements of $G(j)$ are congruent modulo $p^{j+1}$ if and only if the corresponding matrices $S$ are congruent modulo $p^{j+1}$. Hence $[G(j):G(j+1)]=|p^{j}\sk/p^{j+1}\sk|=p^{3}$. The last assertion is proved as in \Cref{lemma:squares_and_commutators}\,(v).
		\end{proof}
		\begin{remark}
			For the normal form $\mathrm{diag}(1,-v,p)$ of \cite{Geometry_p_adic}, the equality
			$[G(j):G(j+1)]=p^3$ is \cite[(59) and Proposition~C.2]{AnielloEtAl2025}, where it is
			obtained from a Cardano decomposition and a Hensel-type lifting. The proof above applies
			to every form of \Cref{theorem:integral}, in particular to those of type $(0,1,1)$, to which
			the results of \cite{AnielloEtAl2025} do not apply directly.
		\end{remark}
		
		Up to a permutation of the coefficients, the forms of \Cref{theorem:integral} have $p$-adic valuations $(0,0,1)$ or $(0,1,1)$: if all valuations are equal, the form is a multiple of a unimodular ternary form, which is isotropic over $\Q_p$.
		
		\begin{corollary}\label{corollary:order_odd_p}
			Let $p$ be an odd prime and let $q=\langle a,b,c\rangle$ be as in \Cref{theorem:integral}, with $\nu_{p}(a)=\nu_{p}(b)=0$ and $\nu_{p}(c)=1$. Then $\Xi_{1}\cong C_{p}^{2}\rtimes D_{p+1}$, where $D_{p+1}$ is the dihedral group of order $2(p+1)$, and
			\begin{equation*}
				|\Xi_{j}|=2(p+1)\,p^{3j-1}\qquad\text{for every } j\geq 1.
			\end{equation*}
		\end{corollary}
		\begin{proof}
			Since $q$ is anisotropic, $\langle a,b\rangle$ is anisotropic, that is, $-ab$ is not a
			square modulo $p$. Let $\mathrm{diag}(1,-v,p)$ be the normal form of
			\cite{Geometry_p_adic}, with $v$ a nonsquare unit, and let
			$u=c/p\in\mathbb{Z}_p^\times$. The unimodular binary lattices $u\langle a,b\rangle$ and
			$\langle 1,-v\rangle$ over $\mathbb{Z}_p$ have discriminants $u^2ab$ and $-v$, which
			differ by a square because $-ab$ and $v$ are both nonsquares. Therefore, they are isometric
			by \cite[92:1]{OMeara1963}, via some $P_0\in\mathrm{GL}_2(\mathbb{Z}_p)$. Since $c/u=p$, the
			matrix $P=P_0\oplus u^{-1}\in\mathrm{GL}_3(\mathbb{Z}_p)$ satisfies
			\begin{equation*}
				P^t\,\big(u\,\mathrm{diag}(a,b,c)\big)\,P=\mathrm{diag}(1,-v,p),
			\end{equation*}
			so that $\mathrm{SO}(q,\mathbb{Q}_p)=P\,\mathrm{SO}(3)_p\,P^{-1}$. Since $P$ is
			invertible over $\mathbb{Z}_p$, reduction modulo $p^j$ gives
			$\Xi_j\cong \mathrm{SO}(3)_p \bmod p^j$, whose order is $2(p+1)p^{3j-1}$ by
			\cite[Proposition~3.5]{AnielloEtAl2025}. For $j=1$, the structure
			$C_p^2\rtimes D_{p+1}$ is \cite[Theorem~III.6]{SvampaLInnocenteManciniWinter}.
		\end{proof}

		\begin{corollary}\label{corollary:011}
			\Cref{corollary:order_odd_p} holds also for the forms of \Cref{theorem:integral} with valuations $(0,1,1)$.
		\end{corollary}
		
		\begin{proof}
			Let $q=\langle a,b,c\rangle$ with $\nu_p(a)=0$ and $\nu_p(b)=\nu_p(c)=1$, let
			$A=\mathrm{diag}(a,b,c)$ and $q^{\ast}=\langle p/a,\,p/b,\,p/c\rangle$, with matrix
			$A^{\ast}=pA^{-1}$ and valuations $(1,0,0)$. Since $1/a=a\cdot a^{-2}$, the form
			$\langle 1/a,1/b,1/c\rangle$ is isometric to $q$, so $q^*$ is similar to $q$ and is
			anisotropic over $\mathbb{Q}_p$. Hence $q^*$ satisfies the hypotheses of \Cref{theorem:integral}, that is $\SO(A^{\ast}) \subset \GL_{3} (\Z_{p})$, and, after a permutation of the coordinates, those of \Cref{corollary:order_odd_p}.
			
			The map $S\mapsto (S^t)^{-1}$ is an automorphism of $\mathrm{GL}_3(\mathbb{Q}_p)$ that
			preserves $\mathrm{GL}_3(\mathbb{Z}_p)$ and commutes with the reduction modulo $p^j$.
			Moreover, since $\mathrm{SO}(A^{-1})=\mathrm{SO}(pA^{-1})$, it maps
			$\mathrm{SO}(q,\mathbb{Q})$ onto $\mathrm{SO}(q^*,\mathbb{Q})$ (cf. \Cref{remark:SOleft_SOright}) and induces isomorphisms between $\Xi_{j} = \pi_{j}(\mathrm{SO}(q,\mathbb{Q}))$ and $\Xi_{j}^{\ast}=\pi_{j}(\mathrm{SO}(q^{\ast},\mathbb{Q}))$, for every $j\geq 1$. Since
			conjugation by a permutation matrix does not change the groups $\Xi_j$ up to
			isomorphism, the claim follows from \Cref{corollary:order_odd_p} applied to $q^{\ast}$.
		\end{proof}
		
		Explicitly, the isomorphism provided in the proof is
		\begin{equation}\label{eq:iso_Xi_Xi*}
			\pi_{j}(\SO(A)) \to \pi_{j}(\SO(A^{\ast})), \quad S \!\!\!\mod p^{j} \mapsto (S^{t})^{-1} \!\!\!\mod p^{j}
		\end{equation} 
		where $(S^{t})^{-1} = ASA^{-1}$, which, however, is not defined over $\Z_{p}$. 
		
		\begin{remark}
			The form $q$ itself is not $\mathbb{Z}_p$-equivalent to a multiple of
			$\mathrm{diag}(1,-v,p)$ (their Jordan decompositions have ranks $(1,2)$ and $(2,1)$),
			while $q^*$ is: up to scaling, $\mathbb{Z}_p^3$ and its dual are the two
			$\mathrm{SO}(q,\mathbb{Q}_p)$-stable lattices. The difference is visible in the groups
			$\Gamma_j$: for the normal form every solution modulo $p^j$ of the defining equations
			lifts \cite[Corollary~C.3]{AnielloEtAl2025}, that is, $\Xi_j=\Gamma_j$, whereas in
			\Cref{example:4-3-12} we have $|\Gamma_1|=432$ and $|\Xi_1|=72$.
		\end{remark}
		
		\begin{example}\label{example:4-3-12}
			Consider the norm form $q(x,y,z) = 4x^2+3y^2+12z^2$ of the quaternion algebra $\Cl^{0}(q) \cong \left( \frac{-4,-3}{\Q}\right)$, which is ramified exactly in the set $\{3,\infty\}$. Indeed, the only odd prime divisor of $ab=12$ is $3$ and the Hilbert symbol is computed as follows
			\begin{equation*}
				(-4,-3)_{3}=(-4,3)_{3}(-4,-1)_{3}=(-4,3)_{3}=\left( \frac{-4}{3}\right)=-1
			\end{equation*}
			because $-4\equiv 2 \pmod 3$ is a nonsquare. It does not ramify at $2$ since $(-4,-3)_{2}=1$.
			
			\smallskip
			
			Hence, $\SO(q,\Q)$ is identified with a subgroup of $\mathrm{SL}_{3}(\Z_3)$. The shape of a matrix in $\SO(q,\Q)$ is
			\begin{scriptsize}
				\begin{equation*}
					\frac{1}{m^2+4n^2+3s^2+12t^2}
					\begin{pmatrix}
						m^2+4n^2-3s^2-12t^2 & 6tm+6ns & 24tn-6ms \\
						-8tm+8ns & m^2-4n^2+3s^2-12t^2 & 8mn+24ts \\
						8tn+2ms & -2mn+6ts & m^2-4n^2-3s^2+12t^2
					\end{pmatrix}.
				\end{equation*}
			\end{scriptsize}
			
			\smallskip
			
			We can define the reduction maps $\pi_{j}$ of $\SO(q,\Q)$ modulo $3^{j}$
				\begin{equation*}
					\pi_{j}\colon \SO(q,\Q)\to \Gamma_{j}:=\{ \bar{X} \in\GL_3(\Z/3^{j}\Z) \colon \bar{X}^t\bar{A}\bar{X}=\bar{A}\}\cap \SL_3(\Z/3^{j}\Z),
				\end{equation*}
				for $j=1,2,\dots$, where
				\begin{equation*}
					\bar{A} = \begin{cases}
						\diag(1,0,0)	& \text{if }j=1,\\
						\diag(4,3,3)	& \text{if }j=2,\\
						\diag(4,3,12)	& \text{if }j\geq 3.
					\end{cases}
				\end{equation*}
				Let $\Xi_{j}:=\pi_{j}(\SO(q,\Q))$ be the image subgroup of the $j$-th reduction. By GAP, we tabulate the following orders
				\begin{center}
					\renewcommand{\arraystretch}{1.12}
					\begin{tabular}{c|c|c|c|c}
						${j}$	& $|\mathrm{SL}_3(\Z/3^{j}\Z)|$ &	$|\Gamma_{j}|$	&	$|\Xi_{j}|$	&	$|P_{j}|$\\
						\hline
						$1$	&	$3^{3}\cdot 2^{4}\cdot 13$	& $432=3^{3}\cdot 2^{4}$	&	$72=3^{2}\cdot 2^{3}$ &	$3^2$\\
						$2$	&	$3^{11}\cdot 2^{4}\cdot 13$	& $3^{7}\cdot 2^{3}$	&	$1944=3^{5}\cdot 2^{3}$	&	$3^{5}$\\
						$3$	&	$3^{19}\cdot 2^{4}\cdot 13$	& $3^{10}\cdot 2^{3}$	&	$52488=3^{8}\cdot 2^{3}$	&	$3^{8}$\\
					\end{tabular}
				\end{center}
				where $P_{j}$ is a Sylow $3$-subgroup of $\Xi_{j}$. The column $|\Xi_{j}|$ agrees with \Cref{proposition:index_odd_p} and with \Cref{corollary:011}: $|\Xi_{j}|=8\cdot 3^{3j-1}$.
				
				The corresponding form $q^{\ast}$ obtained in the proof of \Cref{corollary:011} is $\frac{1}{4}\langle 3, 4, 1 \rangle$ with valuations $(1,0,0)$. For instance, the matrices
				\begin{equation*}
					S=\underbrace{\begin{pmatrix}
						-\frac{1}{2} & \frac{3}{5} & \frac{9}{10} \\
						0 & -\frac{3}{5} & \frac{8}{5} \\
						\frac{1}{2} & \frac{1}{5} & \frac{3}{10} \\
					\end{pmatrix}}_{\text{preserves $q$}} 
					\text{ and }
					S^{\ast}=\underbrace{\begin{pmatrix}
						-\frac{1}{2} & \frac{4}{5} & \frac{3}{10} \\
						0 & -\frac{3}{5} & \frac{2}{5} \\
						\frac{3}{2} & \frac{4}{5} & \frac{3}{10} \\
					\end{pmatrix}}_{\text{preserves $q^{\ast}$}}
				\end{equation*}
				are mapped to each other by \eqref{eq:iso_Xi_Xi*}: $S^{\ast}=ASA^{-1}=(S^t)^{-1}$ with $A=\mathrm{diag}(4,3,12)$, and $\pi_j(S^*)=(\pi_j(S)^t)^{-1}$ for every $j$.
		\end{example}
		
		\smallskip
		
		\begin{example}\label{example:13-30-390}
			The form $q=13x^2+30y^2+390z^2$ has Clifford algebra $\Cl^{0}(q)$ isomorphic to $\left(\frac{-13,-30}{\Q}\right)$. The ramification set is $\{2,3,5,\infty\}$. By \Cref{theorem:integral}, we can define reductions modulo the powers of $3$ and of $5$, and $\SO(q,\Q)$ is identified with a subgroup contained in the intersection of $\mathrm{SL}_3(\Z_3)$ and $\mathrm{SL}_3(\Z_5)$. For $p=2$ the denominators are bounded by \Cref{theorem:iff}, but in this basis the reduction is not defined, in accordance with \Cref{remark:counterexamples_p_equal_2}: for $\bw=(2,1,1)$, the rotation by $\pi$ about $\bw$ is
			\begin{equation*}
				\begin{pmatrix}
					-\frac{46}{59} & \frac{15}{59} & \frac{195}{59} \\[2pt]
					\frac{13}{118} & -\frac{103}{118} & \frac{195}{118} \\[2pt]
					\frac{13}{118} & \frac{15}{118} & \frac{77}{118}
				\end{pmatrix}\in\SO(q,\Q).
			\end{equation*}
			The reduction modulo $2$ becomes possible after passing to a basis of the lattice $L$ of \Cref{proposition:maximal_lattice}.
		\end{example}
		
		\begin{example}\label{example:4-27-108}
			As pointed out in \Cref{remark:not-invariant_changing_by_equivalence}, the form $q'(x,y,z)=4x^{2} + 27 y^{2} + 108 z^{2}$ is equivalent to the form $q(x,y,z)=4x^2+3y^2+12z^2$, which admits reduction modulo 3. The corresponding special orthogonal group changes accordingly: $\SO(q',\Q)=C^{-1}\SO(q,\Q)C$ with $C=\diag(1,3,3)$. By \Cref{corollary:bound}, $3\cdot\SO(q',\Q)\subset\M_{3}\!\left(\Z_{(3)}\right)$, and this is optimal: the entries of $R=(r_{ij})\in\SO(q',\Q)$ which may have a denominator divisible by $3$ are $r_{21}$ and $r_{31}$. The reduction maps of $\SO(q',\Q)$ are therefore defined on the conjugate $C\,\SO(q',\Q)\,C^{-1}=\SO(q,\Q)$.
		\end{example}

	\subsection{Cofiltration over an arbitrary number field} 

		The analogous problem of deciding when the special orthogonal group of a quadratic form can be globally reduced modulo a prime can be settled for any number field. Ostrowski's theorem states that, in the rational numbers, the only places are (up to equivalence) the $p$-adics and the standard one ($p=\infty$). The theorem can be extended to an arbitrary number field.
		\begin{theorem}[Ostrowski]
			Any nontrivial absolute value on a number field $F$ is equivalent to a $\mathfrak p$-adic
			absolute value for a unique prime ideal $\mathfrak p$ of $\mathcal{O}_{F}$ or is equivalent to an absolute value coming from a real or complex embedding of $F$.
		\end{theorem}
		Let $F$ be a number field and $\mathcal{O}_{F}$ its ring of integers. For any prime ideal $\mathfrak p$ of $\mathcal{O}_{F}$, one can consider the completion of $F$ with respect to the $\mathfrak p$-valuation (or, equivalently, a $\mathfrak p$-absolute value) denoted by $F_{\mathfrak{p}}$. This is a local field and the corresponding ring of integers $\mathcal{O}_{F_{\mathfrak{p}}}$ is a discrete valuation ring. Let $\varpi$ denote the \emph{uniformizing parameter} of $\mathcal{O}_{F_{\mathfrak{p}}}$, so that the unique maximal ideal is given by $(\varpi)$. Taking the quotient, $\kappa=\mathcal{O}_{F_{\mathfrak{p}}}/(\varpi)$ is called the \emph{residue field}. With a ternary quadratic form $q=\langle a,b,c\rangle$ over $F$, one can associate the quaternion algebra $\mathcal{A}=\left(\frac{-bc, -ac}{F}\right)$. The ramification set $\Ram(\mathcal{A})$ is the set of places $\mathfrak{p}$ of $F$ such that $\mathcal{A}$ ramifies at $\mathfrak{p}$, that is, $\mathcal{A}\otimes F_\mathfrak{p}$ is a division algebra; equivalently, the Hilbert symbol $(-bc,-ac)_{\mathfrak p}$ is $-1$, that is, $q$ is anisotropic over $F_{\mathfrak{p}}$.
		
		\begin{proposition}\label{proposition:number_field}
			Let $q$ be a non-degenerate ternary quadratic form over a number field $F$, let $\mathcal{A}$ be its quaternion algebra and let $\mathfrak{p}$ be a prime of $\mathcal{O}_{F}$. Then the entries of the matrices of $\SO(q,F)$, in any fixed basis, have $\mathfrak{p}$-adic valuation bounded from below if and only if $\mathfrak{p}\in\Ram(\mathcal{A})$. In this case, in a basis of $F^{3}$ which is an $\mathcal{O}_{F_{\mathfrak{p}}}$-basis of the lattice $L_{\mathfrak{p}}=\{\bv\in F_{\mathfrak{p}}^{3}\colon q(\bv)\in\mathcal{O}_{F_{\mathfrak{p}}}\}$, we have
			\begin{equation*}
				\SO(q,F)\subset\GL_{3}(\mathcal{O}_{F,(\mathfrak{p})}),\qquad \text{ where } \quad \mathcal{O}_{F,(\mathfrak{p})}=F\cap\mathcal{O}_{F_{\mathfrak{p}}},
			\end{equation*}
			and the reduction maps
			\begin{equation*}
				\pi_{j} \colon \SO(q,F) \to \GL_3 \left(\mathcal{O}_{F}/{\mathfrak{p}}^{j}\right) \cong \GL_3 \left( \mathcal{O}_{F_{\mathfrak{p}}}/{\mathfrak p}^{j}\mathcal{O}_{F_{\mathfrak{p}}} \right),
			\end{equation*}
			with ${\mathfrak p}\mathcal{O}_{F_{\mathfrak{p}}}=\left( \varpi \right)$, are defined for every $j\geq 1$. The inverse limit of the images is $\SO(q,F_{\mathfrak{p}})$.
		\end{proposition}
		\begin{proof}
			The proofs of \Cref{lemma:density}, \Cref{theorem:iff} and \Cref{corollary:inverse_limit} carry over, using \Cref{proposition:maximal_lattice} over $F_{\mathfrak{p}}$ and the density of $F$ in $F_{\mathfrak{p}}$. A basis of $L_{\mathfrak{p}}$ can be chosen in $F^{3}$ because $\GL_{3}(\mathcal{O}_{F_{\mathfrak{p}}})$ is open in $\GL_{3}(F_{\mathfrak{p}})$ and $F^{3}$ is dense in $F_{\mathfrak{p}}^{3}$. Finally, $\mathcal{O}_{F}/\mathfrak{p}^{j}\cong\mathcal{O}_{F_{\mathfrak{p}}}/\mathfrak{p}^{j}\mathcal{O}_{F_{\mathfrak{p}}}$.
		\end{proof}
		
		\begin{remark}
			The same arguments apply to forms in $n=2$ and $n=4$ variables which are anisotropic over $\Q_{p}$. For $n\geq 5$ every form is isotropic over $\Q_{p}$, so that, by weak approximation for special orthogonal groups, the denominators of $\SO(q,\Q)$ are unbounded at every prime.
		\end{remark}

\section{Truncated logarithms of special orthogonal matrices}\label{section:Truncated logarithms}

	Every matrix of the kernel $G(1)$ of the reduction modulo $p$ can be written as $I_{3}+pX$, with $X\in\M_{3}(\Z_{p})$. By \Cref{lemma:squares_and_commutators}\,(v) and \Cref{proposition:index_odd_p}, we have $[G(i),G(j)]\subseteq G(i+j)$, so that the group $G(1)/G(k)$ is nilpotent of class at most $k-1$. Over $\R$, the group commutator of two exponential matrices is given by
	\begin{equation}\label{eq:commutator_of_exps}
		\exp(tX)\exp(tY)\exp(-tX)\exp(-tY)=\exp\bigl(t^{2}[X,Y]+O(t^{3})\bigr),
	\end{equation}
	see \cite[Theorem 2.12.4, p.~97]{Varadarajan1984}. Its $p$-adic counterpart is the fact that the leading term of the commutator of two elements of the filtration is given by the Lie bracket, as in \Cref{lemma:squares_and_commutators}\,(iv) and (v). Note, however, that the Baker--Campbell--Hausdorff series has denominators, so that it does not give a polynomial identity on $G(1)/G(k)$ when $p$ is small with respect to the nilpotency class. Moreover, for $p=2$ the exponential and the logarithm are mutually inverse only on $G(2)$. For this reason, in this section we compute logarithms in closed form for some explicit families of rotations.
	
	\subsection{Rotations about the coordinate axes}
	
		Let $q=\langle a,b,c\rangle$ be a ternary diagonal form, anisotropic over $\Q$, with matrix $A=\diag(a,b,c)$, and let $\{\be_{1},\be_{2},\be_{3}\}$ be the standard basis. Put $\delta_{1}=bc$, $\delta_{2}=ac$, $\delta_{3}=ab$ and
		\begin{equation*}
			L_{1}=\begin{pmatrix} 0&0&0\\ 0&0&-c\\ 0&b&0 \end{pmatrix},\qquad
			L_{2}=\begin{pmatrix} 0&0&c\\ 0&0&0\\ -a&0&0 \end{pmatrix},\qquad
			L_{3}=\begin{pmatrix} 0&-b&0\\ a&0&0\\ 0&0&0 \end{pmatrix}.
		\end{equation*}
		The matrices $AL_{i}$ are skew-symmetric, that is, $L_{i}$ belongs to the Lie algebra 
		\begin{equation*}
			\mathfrak{so}(A) = \{L \mid L^{t}A+AL=0\}
		\end{equation*}
		of $\SO(A)$. Moreover, $L_{i}\be_{i}=0$ and $L_{i}^{3}=-\delta_{i}L_{i}$. For the standard form, $L_{i}$ is the matrix $S_{\be_{i}}$ of the vector product $\bw\mapsto \be_{i}\times \bw$.
		
		\begin{proposition}\label{proposition:axis_rotations}
			Let $H_{i}=\{X\in\SO(A,\Q)\colon X\be_{i}=\be_{i}\}$ be the stabilizer of $\be_{i}$. Then
			\begin{equation}\label{eq:axis_rotation}
				H_{i}=\left\{R_{i}(m,n) \mid (m,n)\in\Z^{2}, \ (m,n)\neq (0,0) \right\}
			\end{equation}
			where
			\begin{equation*}
				R_{i}(m,n)=I_{3}+\frac{2mn}{m^{2}+\delta_{i}n^{2}}L_{i} + \frac{2n^{2}}{m^{2}+\delta_{i}n^{2}} L_{i}^{2} .
			\end{equation*}
			The map
			\begin{equation*}
				R_{i}(m,n) \mapsto \frac{m+n\sqrt{-\delta_{i}}}{m-n\sqrt{-\delta_{i}}}
			\end{equation*}
			is an isomorphism of $H_{i}$ onto the group of the elements of norm $1$ of $\Q(\sqrt{-\delta_{i}})$.
		\end{proposition}

		\begin{proof}
			Let $\{i,j,l\}=\{1,2,3\}$ and $V_{i}=\langle \be_{j},\be_{l}\rangle$, the orthogonal complement of $\be_{i}$. An element $X\in H_{i}$ preserves $V_{i}$, so $X=1\oplus g$ with $g$ in the special orthogonal group of the binary form $q'=\langle a_{j},a_{l}\rangle$ induced on $V_{i}$, where $a_{1}=a$, $a_{2}=b$, $a_{3}=c$, and let $B$ be the corresponding matrix. Let $J$ be the restriction of $L_{i}$ to $V_{i}$, so that $J^{2}=-\delta_{i}I_{2}$. The form $q'$ must be anisotropic, hence $-\delta_{i}$ is not a square in $\Q$ and $E=\Q[J]\cong\Q(\sqrt{-\delta_{i}})$ is a field, equal to the centralizer of $J$ in $\M_{2}(\Q)$.	The Lie algebra of $\SO(B)$ is the line spanned by $J$, and for $g\in\SO(B)$ we have $gJg^{-1}=J$, because $g^{t}BJg=BJ$ and $B$ invertible. Hence $g\in E$, that is $g=x+yJ$ with $x,y\in\Q$, and $g^{t}Bg=(x^{2}+\delta_{i}y^{2})B$ gives $x^{2}+\delta_{i}y^{2}=1$. Conversely, every such $g$ lies in $\SO(B)$.
			
			By Hilbert's Theorem 90, every element of norm $1$ of $E$ is $u/\bar u$ for some $u=m+nJ$, for some $(m,n) \in\Z^{2}\setminus\{(0,0)\}$, where $\bar u = m-nJ$. Therefore, we get
			\begin{equation}\label{eq:u-x-y}
				\frac{u}{\bar u}=\frac{u^{2}}{u\bar u}=x+yJ,\qquad x=\frac{m^{2}-\delta_{i}n^{2}}{m^{2}+\delta_{i}n^{2}},\quad y=\frac{2mn}{m^{2}+\delta_{i}n^{2}}.
			\end{equation}
			Finally, $X=1\oplus(x+yJ)=I_{3}+yL_{i}+\frac{1-x}{\delta_{i}}L_{i}^{2}$, because $L_{i}^{2}$ acts as $-\delta_{i}$ on $V_i$ and as $0$ on $\be_i$ and $\frac{1-x}{\delta_{i}}=\frac{2n^{2}}{m^{2}+\delta_{i}n^{2}}$.
		\end{proof}
		
		\smallskip
		
		For the standard form, 
		\begin{equation*}
			R_{1}(m,n) =  \frac{1}{m^{2}+n^{2}} \left(\begin{matrix}
				m^{2}+n^{2} & 0 & 0 \\
				0 & m^{2}-n^{2} & -{2mn} \\
				0 & {2mn} &  m^{2}-n^{2}
			\end{matrix} \right)
		\end{equation*}
		is the matrix \eqref{eq:int_par_SO3Q} with parameters $(m,-n,0,0)$. The logarithms of these matrices can be computed in closed form. Let $D_{i}=R_{i}(0,1)$, the rotation by $\pi$ about $\be_{i}$.
		
		\begin{proposition}\label{proposition:log_axis_rotations}
			Let $p$ be a prime, let $m,n$ be nonzero integers and $t=n/m$.
			\begin{enumerate}[label=\textup{(\roman*)}]
				\item If $\nu_{p}(\delta_{i}t^{2})\geq 1$, then the series $\log R$ converges at $R=R_{i}(m,n)$ in $\M_{3}(\Q_{p})$, and
				\begin{equation}\label{eq:log_axis}
					\log R_{i}(m,n)=\lambda(t)\,L_{i}, \quad \text{ where } \quad  \lambda(t)=2\sum_{j\geq 0}\frac{(-\delta_{i})^{j}\,t^{2j+1}}{2j+1}\in\Q_{p}.
				\end{equation}
				If moreover $\nu_{p}(\delta_{i}t^{2})\geq 2$, then $\exp(\lambda(t)L_{i})$ converges and equals $R_{i}(m,n)$.
				
				\smallskip
				
				\item If $p=2$ and $\nu_{2}(\delta_{i}t^{2})\leq -1$, then $R_{i}(m,n)=R_{i}(-\delta_{i}n,m)\,D_{i}$, the logarithm converges at $R_{i}(m,n)$, and $\log R_{i}(m,n)=\lambda(t^{*})L_{i}$ with $t^{*}=-1/(\delta_{i}t)$.
			\end{enumerate}
		\end{proposition}

		\begin{proof}
			On $\Q_{p}\be_{i}$ the matrices $L_{i}$ and $R=R_{i}(m,n)$ act as $0$ and $1$. With the notation of the proof of \Cref{proposition:axis_rotations}, we work in the commutative algebra $\Q_{p}[J]$, with $J^{2}=-\delta_{i}$. Put $w=tJ\in \Q_{p}[J]$. We have $w^{2}=-\delta_{i}t^{2}$ and that $1-w$ is invertible since $(1+w)(1-w)=1-w^{2}=1+\delta_{i}t^{2}\neq 0$. Moreover,
			\begin{equation*}
				z:=\frac{1+w}{1-w} = x+ yJ = R|_{V_{i}}
			\end{equation*}			
			\begin{enumerate}[label=\textup{(\roman*)}]
				\item Since $w^{2k}=(-\delta_{i}t^{2})^{k}$ and $\nu_{p}(\delta_{i}t^{2})\geq 1$, the powers of $w$ tend to $0$. The element $z-1=2w(1-w)^{-1}$ is topologically nilpotent, and the series of $\log R$ converges, with $\log R=0\oplus\log z$. In the commutative algebra $\Q_{p}[J]$ we have, for topologically nilpotent $w$,
				\begin{equation*}
					\log z=\log(1+w)-\log(1-w)=2\sum_{j\geq 	0}\frac{w^{2j+1}}{2j+1}=2\sum_{j\geq 0}\frac{(-\delta_{i}t^{2})^{j}}{2j+1}\,tJ=\lambda(t)J,
				\end{equation*}
				which gives \eqref{eq:log_axis}.
				
				Let now $\nu_{p}(\delta_{i}t^{2})\geq 2$. The $p$-adic valuation of the $j$-th term of $\lambda(t)$ is $\nu_{p}(2t)+j\,\nu_{p}(\delta_{i}t^{2})-\nu_{p}(2j+1)$. Hence  $(\lambda(t)J)^{2}=-\delta_{i}\lambda(t)^{2}$ has valuation at least $2\nu_{p}(2)+2>2/(p-1)$, so the exponential converges at $\lambda(t)J$ and is the inverse of the logarithm there.
				
				\item Let $w^{*}=t^{*}J=-J/(\delta_{i}t)=(tJ)^{-1}=w^{-1}$. Then $(1+w^{*})/(1-w^{*})=(w+1)/(w-1)=-z$, that is, $R_{i}(-\delta_{i}n,m)=R\,D_{i}$, since $D_{i}=1\oplus -I_{2}$ and $t^{*}=m/(-\delta_{i}n)$. Now $\nu_{2}(\delta_{i}t^{*2})=-\nu_{2}(\delta_{i}t^{2})\geq 1$, so (i) applies to $R_{i}(-\delta_{i}n,m)$. Moreover $D_{i}-I_{3}=-2(0\oplus I_{2})$ is topologically nilpotent and $D_{i}^{2}=I_{3}$, so $\log D_{i}=\frac12\log D_{i}^{2}=0$. Since $R_{i}(-\delta_{i}n,m)$ and $D_{i}$ commute, $\log R=\log R_{i}(-\delta_{i}n,m)+\log D_{i}=\lambda(t^{*})L_{i}$.
			\end{enumerate}
		\end{proof}
		
		\begin{remark}
			When $\delta_{i}>0$, the scalar $\lambda(t)$ is the $p$-adic analogue of $\frac{2}{\sqrt{\delta_{i}}}\arctan(\sqrt{\delta_{i}}\,t)$, which is the angle of $R_{i}(m,n)$ over $\R$ in the normalization of \eqref{eq:log_axis}. By the valuation formula in the proof of \Cref{proposition:log_axis_rotations}\,(i), only finitely many terms of \eqref{eq:log_axis} are needed to compute $\log R_{i}(m,n)$ modulo $p^{j}$: these are the \emph{truncated logarithms}.
		\end{remark}
		
		\begin{example}
			Let $q$ be the standard form and $p=2$, so that $\delta_{1}=1$. The generator $B_{x}$ in \eqref{eq:generators_Xi_j} is $R_{1}(2,-1)$, with $t=-\frac12$ and $\nu_{2}(t^{2})=-2$. By \Cref{proposition:log_axis_rotations}\,(ii),
			\begin{equation*}
				\mathfrak{b}_{x}=\log B_{x}=\lambda(2)\,L_{1}, \quad  \text{where} \quad \lambda(2)=2\left(2-\frac{8}{3}+\frac{32}{5}-\frac{128}{7}+\cdots\right).
			\end{equation*}
			The $j$-th term has $2$-adic valuation $2+2j$, so modulo $2^{6}$ only $j=0,1$ count, and $\lambda(2)\equiv 4-\frac{16}{3}\equiv 20\pmod{64}$. By (i), the same $\lambda(2)$ determines the logarithm of $R_{1}(1,2)=B_{x}D_{1}$: the logarithm is not injective on $G(1)$, in accordance with the fact that $D_{1}$ has order $2$.
		\end{example}
	
		\begin{example}			
			Consider again the norm form $q(x,y,z) = 4x^{2} + 3y^{2} + 12 z^{2}$ of \Cref{example:4-3-12} having ramification set $\{3,\infty\}$. Hence, $\delta_{1}=36$, $\delta_{2}=48$, $\delta_{3}=12$, and
			\begin{equation*}
				L_{1} = \begin{pmatrix}
					0 & 0 & 0 \\
					0 & 0 & -12 \\
					0 & 3 & 0
				\end{pmatrix}.
			\end{equation*}
			 Let
			\begin{equation*}
				R_{x} = R_{1}(2,1)  = \begin{pmatrix}
					1 & 0 & 0 \\
					0 & -\frac{4}{5} & -\frac{6}{5}\\
					0 & \frac{3}{10}& -\frac{4}{5}
				\end{pmatrix}
			\end{equation*}
			be a matrix of $\SO(q,\Q)$, which lies in $G(1)$, and set $\mathfrak{r}_{x}=\log(R_{x})$.  This is the matrix $M(2,-3,0,0)$ in the parametrization via quaternions.  Since $t=\frac12$ and $\nu_{3}(\delta_{1}t^{2})=\nu_{3}(9)=2$, the logarithm converges, $R_{x}=\exp(\lambda(\tfrac12)L_{1})$ and
			\begin{equation*}
				\mathfrak{r}_{x}=\lambda(\tfrac12)\,L_{1}, \quad \text{ where } \quad \lambda(\tfrac12)=2\left(\frac12-\frac{36}{24}+\frac{1296}{160}-\cdots\right).
			\end{equation*}
			The $j$-th term has $3$-adic valuation $2j-\nu_{3}(2j+1)$, so modulo $81$ only $j=0,1$ count, and $\lambda(\tfrac12)\equiv 1-3=-2\pmod{81}$:
			\begin{equation*}
				\mathfrak{r}_{x} = \log R_{x} \equiv \begin{pmatrix}
					0 & 0 & 0 \\
					0 & 0 &-3 \\
					0 & 3 & 0
				\end{pmatrix} \!\! \mod 9 \equiv \begin{pmatrix}
				0 & 0 & 0 \\
				0 & 0 & 24 \\
				0 & -6 & 0
			\end{pmatrix} \!\! \mod 81 .
			\end{equation*}
		\end{example}

\section*{Acknowledgements}
	
	The author is supported by the "National Group for Algebraic and Geometric Structures and their Applications" (GNSAGA -- INdAM).

\section*{Declaration of competing interest}

	The author declares no competing interests.

\section*{Use of generative AI tools}
	Generative AI tools (Anthropic's Claude models) were used to check the arguments of a draft written by the author, to propose proofs and simplifications, to carry out computer verifications of the examples and of the group orders, and to improve the presentation. All output was verified and rewritten by the author, who takes full responsibility for the content.

\printbibliography

\end{document}